\documentclass[11pt,a4paper]{article}
\usepackage[T1]{fontenc}
\usepackage{lmodern}
\usepackage[a4paper,margin=25mm]{geometry}
\usepackage{enumitem}
\setlist[enumerate]{itemsep=2pt,topsep=4pt}
\usepackage{amsmath,amssymb,amsthm,mathtools}
\allowdisplaybreaks[2]
\usepackage{bm}

\usepackage[hidelinks]{hyperref}
\usepackage{microtype}
\numberwithin{equation}{section}
\newtheorem{theorem}{Theorem}[section]
\newtheorem{lemma}[theorem]{Lemma}
\newtheorem{proposition}[theorem]{Proposition}
\newtheorem{corollary}[theorem]{Corollary}
\theoremstyle{remark}
\newtheorem{remark}[theorem]{Remark}
\newcommand{\R}{\mathbb R}
\newcommand{\Sn}{\mathbb S}
\newcommand{\Cset}{\mathfrak C}
\newcommand{\supp}{\operatorname{supp}}
\newcommand{\dist}{\operatorname{dist}}
\newcommand{\sgn}{\operatorname{sgn}}
\newcommand{\Div}{\operatorname{div}}
\newcommand{\interior}{\operatorname{int}}
\newcommand{\conv}{\operatorname{conv}}
\newcommand{\norm}[1]{\left\|#1\right\|}
\title{Uncountably Many Smooth Acoustic Media\\
with Strictly Convex Supports Sharing a Nonzero\\
Far-Field Pattern for a Single Plane Wave}
\author{%
  Huaian Diao\textsuperscript{1}\qquad
  Xiaoxu Fei\textsuperscript{1}\qquad
  Hongyu Liu\textsuperscript{2}\\[0.7em]
  \small \textsuperscript{1}School of Mathematics, Jilin University, Changchun, P. R. of China.\\
  \small \textsuperscript{2}Department of Mathematics, City University of Hong Kong, Kowloon, Hong Kong SAR, China.\\[0.4em]
  \small \emph{E-mail addresses:} \href{mailto:diao@jlu.edu.cn}{\nolinkurl{diao@jlu.edu.cn}} (H. Diao),
  \href{mailto:xiaoxufei21@gmail.com}{\nolinkurl{xiaoxufei21@gmail.com}} (X. Fei),\\
  \small \href{mailto:hongyu.liuip@gmail.com}{\nolinkurl{hongyu.liuip@gmail.com}},
  \href{mailto:hongyliu@cityu.edu.hk}{\nolinkurl{hongyliu@cityu.edu.hk}} (H. Liu).%
}
\hypersetup{pdfauthor={Huaian Diao, Xiaoxu Fei, Hongyu Liu}}
\date{}
\begin{document}
\maketitle
\begin{abstract}
For any prescribed incident plane wave in dimension $n\geq2$, we construct uncountably many smooth, compactly supported, nonnegative acoustic contrasts that generate the same nonzero complex far-field pattern. Their supports are strictly nested and strictly convex, with smooth boundaries of everywhere positive principal curvatures. Starting from a resonantly tuned ball, we combine a uniform estimate over all positive angular degrees with a spherical mean identity to produce a transverse zero of the total field in an exterior section. A multiplier built from the associated stream function alters the contrast locally while preserving the exterior field, and a contraction argument fits the reference medium to the stream-function level sets that determine the supports. As the multiplier amplitude tends to zero, the contrasts and total fields converge to a common reference contrast and field in every finite-order smooth norm, while each support remains fixed. For pointwise ordered coefficients, we establish a complementary local uniqueness theorem.
\end{abstract}



\section{Introduction}\label{sec:1}
Does the far-field pattern of a single incident plane wave at a fixed frequency determine the support of an acoustic inhomogeneity? In dimension $n\geq2$, the full far-field kernel depends on $2(n-1)$ angular variables. Fixing the incident direction leaves $n-1$ variables, the same number as in a local graph of the support boundary. We answer this single-wave Schiffer problem in the negative for smooth acoustic media: for every choice of wavenumber and incident direction, there exist uncountably many nonnegative contrasts with distinct strictly convex supports that produce the same nonzero far-field pattern.

\subsection{Mathematical formulation and main results}\label{sec:1.1}
Let $n\geq2$ be an integer, $k>0$ the wavenumber and $d\in\Sn^{n-1}=\{x\in\R^n:|x|=1\}$ the incident direction. Write $B_R=\{x\in\R^n:|x|<R\}$ and $B_R(x)=x+B_R$ for $R>0$ and $x\in\R^n$. Unless specified otherwise, the squared relative refractive index $q$ is real and positive with $q-1\in C_c^\infty(\R^n;\R)$. With $i$ denoting the imaginary unit, the incident plane wave $u^i$, scattered field $u^s$ and total field $u$ satisfy
\begin{equation}\label{eq:1.1}
 u^i(x)=e^{ikd\cdot x},\qquad u=u^i+u^s,\qquad (\Delta+k^2q)u=0\qquad\text{in }\R^n,
\end{equation}
where $r=|x|$, $\hat x=x/r$ for $x\ne0$, and $u^s$ satisfies the Sommerfeld radiation condition
\begin{equation}\label{eq:1.2}
 \partial_r u^s-iku^s=o\bigl(r^{-(n-1)/2}\bigr),\qquad r=|x|\to\infty,
\end{equation}
uniformly in $\hat x$. The complex far-field pattern $u^{s,\infty}$ is defined by
\begin{equation}\label{eq:1.3}
 u^s(r\hat x)=r^{-(n-1)/2}e^{ikr}\bigl(u^{s,\infty}(\hat x;k,d)+O(r^{-1})\bigr),\qquad r\to\infty.
\end{equation}
In this constant-density model we consider the following coefficients with nonnegative contrast:
\[
 \mathcal A_R=\{q\in C^\infty(\R^n;\R): q\geq1,\ \supp(q-1)\Subset B_R\}.
\]
Here $E\Subset U$ means that $\overline E$ is a compact subset of $U$. For any $q\in\bigcup_{R>0}\mathcal A_R$, set
\[
 G(q)=\{x\in\R^n:q(x)>1\},\qquad \Omega(q)=\supp(q-1)=\overline{G(q)}.
\]
Subscripts on fields and far fields refer to the corresponding coefficients. For $q,\tilde q\in\mathcal A_R$ and fixed $(k,d)$, the inverse support problem asks whether equality of the complex far fields in every observation direction forces equality of the supports:
\[
 u^{s,\infty}(\cdot;k,d)=\tilde u^{s,\infty}(\cdot;k,d)\not\equiv0
 \quad\Longrightarrow\quad \Omega(q)=\Omega(\tilde q),
\]
where $u,\tilde u$ correspond to $q,\tilde q$, respectively.

We begin by fixing a few notation and sign conventions. Let $\Cset\subset[0,1]$ be the middle-thirds Cantor set, and take the principal curvatures of spheres to be positive (so strictly convex domains have positive boundary curvature). In Euclidean coordinates we set $\norm{f}_{C^m(K)}=\max_{|\alpha|\leq m}\sup_{x\in K}|\partial^\alpha f(x)|$ for integers $m\geq0$ and multi-indices $\alpha$, with the analogous one-variable norm on angular intervals. Smooth dependence on a closed parameter interval or rectangle means smooth extendibility to a neighborhood in the indicated norm. Positive constants denoted by $C$ with or without subscripts may change between estimates unless fixed explicitly.

The counterexamples depend on two parameters: $t$ selects the support geometry, whereas $\varepsilon$ governs the perturbation amplitude away from a fixed reference medium without altering that support.

\begin{theorem}\label{thm:1.1}
For every prescribed integer $n\geq2$, $k>0$ and $d\in\Sn^{n-1}$, there exist $R>0$, $\varepsilon_*>0$, a reference coefficient $q_b\in\mathcal A_R$, and a family
\[
 q_{t,\varepsilon}\in\mathcal A_R,\qquad t\in\Cset,\quad 0<\varepsilon\leq\varepsilon_*,
\]
with
\begin{equation}\label{eq:1.5}
 q_{0,\varepsilon}=q_b.
\end{equation}
Let $u_b$ and $u_{t,\varepsilon}$ denote the total fields for $q_b$ and $q_{t,\varepsilon}$, respectively. For $n\geq3$ the coefficients $q_b,q_{t,\varepsilon}$ can all be chosen invariant under every orthogonal transformation fixing $d$. The following assertions hold for every $t\in\Cset$ and $0<\varepsilon\leq\varepsilon_*$.
\begin{enumerate}[label=\textup{(\roman*)}]
\item The supports $\Omega_t=\Omega(q_{t,\varepsilon})$ are independent of $\varepsilon$, and for all $s,t\in\Cset$ with $s<t$,
\begin{equation}\label{eq:1.6}
 \Omega_s\subsetneq\Omega_t,\qquad \interior(\Omega_t\setminus\Omega_s)\neq\varnothing.
\end{equation}
In addition, $G_t=G(q_{t,\varepsilon})=\interior\Omega_t$ is a nonempty strictly convex domain with $C^\infty$ boundary and everywhere positive principal curvatures.
\item The corresponding far-field patterns satisfy
\begin{equation}\label{eq:1.7}
 u_{t,\varepsilon}^{s,\infty}=u_b^{s,\infty}\not\equiv0.
\end{equation}
\item For every integer $m\geq0$, there exists a constant $C_m>0$, independent of $t$ and $\varepsilon$, such that
\begin{equation}\label{eq:1.8}
 \norm{q_{t,\varepsilon}-q_b}_{C^m(\R^n)}+\norm{u_{t,\varepsilon}-u_b}_{C^m(\R^n)}\leq C_m\varepsilon t.
\end{equation}
\end{enumerate}
\end{theorem}

For fixed $\varepsilon$, the family extends to $t\in[0,1]$. The fields vary smoothly with $t$, and the supports vary continuously in the Hausdorff metric. For nonempty compact subsets $K,L$ of the same Euclidean space, let $\dist(x,L)=\inf_{y\in L}|x-y|$ and $\dist(K,L)=\inf_{x\in K}\dist(x,L)$. Let
\[
 d_H(K,L)=\max\Bigl\{\sup_{x\in K}\dist(x,L),\sup_{y\in L}\dist(y,K)\Bigr\}
\]
denote their Hausdorff distance.

\begin{proposition}\label{prop:parameter-dependence}
The family constructed in Theorem~\ref{thm:1.1} can be chosen for all $t\in[0,1]$ and $0<\varepsilon\leq\varepsilon_*$, with $q_{t,\varepsilon}\in\mathcal A_R$. Equations \eqref{eq:1.5}, \eqref{eq:1.7} and \eqref{eq:1.8} hold on this entire parameter set, and \eqref{eq:1.6} holds for all $0\leq s<t\leq1$. The supports $\Omega_t=\Omega(q_{t,\varepsilon})$ and the positive contrast regions $G_t=G(q_{t,\varepsilon})$ are independent of $\varepsilon$. Each $G_t$ is bounded, nonempty and connected, and $\R^n\setminus\Omega_t$ is connected.

For each fixed $\varepsilon$, the maps $t\mapsto q_{t,\varepsilon}-q_b$ and $t\mapsto u_{t,\varepsilon}-u_b$ are smooth in every $C^m(\R^n)$ norm. There exist a smooth strictly increasing function $c:[0,1]\to\R$ and constants $C_-,C_+>0$ such that
\[
 C_-(c(t)-c(s))\leq d_H(\Omega_s,\Omega_t)
 \leq C_+(c(t)-c(s)),\qquad 0\leq s<t\leq1.
\]
Hence the support family is Hausdorff continuous.
\end{proposition}

Theorem~\ref{thm:2.1} gives a contrasting conclusion for pointwise ordered coefficients: for a fixed smooth positive $q$, equality of the single-wave far fields forces $\tilde q=q$ whenever the two coefficients are ordered and sufficiently close in $L^\infty(B_R)$ or $L^{p_0}(B_R)$, where $p_0=\max\{2,n/2\}$ and both contrasts are compactly supported in $B_R$. Since the $L^\infty$ threshold is uniform near $q_b$ by \eqref{eq:2.6}, applying \eqref{eq:1.8} to both members of a pair yields the following consequence.

\begin{corollary}\label{cor:absence-order}
Possibly after decreasing $\varepsilon_*$, any two distinct coefficients $q$ and $\tilde q$ in the extended family of Proposition~\ref{prop:parameter-dependence} satisfy
\[
 \inf_{\R^n}(\tilde q-q)<0<\sup_{\R^n}(\tilde q-q).
\]
\end{corollary}

\begin{remark}
For each prescribed $(k,d)$, the reference medium $q_b$ generates the common pattern in \eqref{eq:1.7}. By Rellich's lemma, all the total fields in the family coincide outside $\overline B_R$. The strict inclusion in \eqref{eq:1.6} allows $\partial\Omega_s$ and $\partial\Omega_t$ to share open patches while $\Omega_t\setminus\Omega_s$ contains an open ball.
\end{remark}

\begin{remark}
In the constructed family, $\Omega_t$ is convex (and indeed smooth and strictly convex) precisely for $t\in\Cset$. For $t\in[0,1]\setminus\Cset$, a supporting hyperplane meets $\Omega_t$ in exactly two points, by the switching argument following Proposition~\ref{prop:5.1} and the identification \eqref{eq:6.20}, so $\Omega_t$ is not convex for $t\in[0,1]\setminus\Cset$.
\end{remark}

\subsection{Background and related literature}\label{sec:1.2}
The question of how many incident plane waves suffice to identify a scatterer goes back to Schiffer's uniqueness theorem for sound-soft obstacles \cite{LP67,CK18}. At a fixed wavenumber, the far-field patterns for infinitely many distinct incident directions determine a bounded sound-soft obstacle with smooth boundary and connected exterior. Indeed, two distinct obstacles with identical data would give rise to infinitely many linearly independent Dirichlet eigenfunctions at the same eigenvalue in a bounded region between them, contradicting finite multiplicity. For connected sound-soft obstacles in three dimensions, an a priori bound on the size of the obstacle reduces the number of incident waves required to a finite number, and to one for a sufficiently small enclosing ball \cite{CS83,CCM00}.

The \emph{single-wave Schiffer problem} asks whether the far-field pattern of one incident plane wave uniquely determines the obstacle \cite{BL21,CK13}. For sound-soft polyhedral scatterers with connected exterior, reflection and analytic continuation yield an affirmative answer \cite{AR05,AR06,LZ06}. For polygonal obstacles, the nodal structure of Laplacian eigenfunctions yields uniqueness results for the shape and surface impedance from finitely many far-field patterns \cite{CDLZ20}. In three dimensions, single-measurement uniqueness results are available for certain polyhedral impedance obstacles and diffraction gratings \cite{CDLZ22}. For a systematic account of the role of spectral geometry in inverse scattering, see \cite{DL23}. The role of geometry is particularly clear in impedance scattering \cite[Theorems~1.1, 1.4 and 1.5]{DLT26}. In dimensions $n\geq3$, a single plane wave determines a general polyhedral obstacle and its piecewise constant impedance with positive imaginary part. In dimensions two and three, two distinct smooth strictly convex obstacles can have the same nonzero far-field pattern under a common smooth spatial impedance. In three dimensions, a smooth family of pairwise distinct such obstacles shares the same nonzero pattern for a fixed spatial impedance of class $C^{1,\alpha}$ for some $0<\alpha<1$.

For penetrable media, the corresponding question concerns the support of the contrast \cite{BL21}. For results with all incident directions in transmission and sound-hard scattering, see \cite{I90,KK93}. In three dimensions the full far-field kernel at a fixed frequency determines a smooth compactly supported perturbation of the squared refractive index \cite[Theorem~5.5]{CCM00}; see also \cite{CK13,N94}. For a single incident wave, the key issue is how the behavior of the contrast at the boundary affects recovery of its support.

When two media share the same single-wave far field, their total fields coincide in the unbounded component of the common exterior. At an exposed corner of one support lying outside the other, the fields must therefore have matching Cauchy data on the adjacent faces. Complex geometrical optics solutions and local transmission analysis can rule out this matching under suitable regularity and finite-order nonvanishing conditions on the contrast \cite{BPS14,EH18}. This mechanism yields single-wave shape determination for convex polygons and for classes of polyhedra \cite{EH18,HSV16}. With additional quantitative bounds and nonvanishing conditions on the total fields, stability estimates are available for convex polygons and cuboids \cite{BLstab}. Under suitable vertex conditions, a single measurement also determines piecewise constant indices on nested convex polyhedra or a common admissible polyhedral partition \cite{BL20}.

For media with a conductive interface, the behavior of transmission eigenfunctions near corners yields conditional shape identification results \cite{DCL21,DFL25}, and a unique continuation principle for coupled elliptic systems further establishes single-measurement uniqueness for generalized conductive scatterers \cite{DFL25b}. In two dimensions, a single far-field measurement can also determine material and interface parameters for certain piecewise conductive media with nested polygons or polygonal cells \cite{CDL20}.

For smooth boundaries, quantitative scattering criteria relate the contrast and the incident field to the support diameter or to the geometry near a high-curvature point \cite{BL21}. Related geometric methods give information on the number and approximate locations of small, separated components in elastic scattering \cite{DFL26}. In the class $\mathcal A_R$, every derivative of the contrast vanishes on the support boundary:
\[
 \partial^\alpha(q-1)(x)=0\qquad (x\in\partial\Omega(q),\ |\alpha|\geq0).
\]
Theorem~\ref{thm:1.1} shows that in this class a single nonzero far-field pattern can be shared by uncountably many strictly nested supports, each with everywhere positive principal curvatures.

The distinction between the support of the contrast and the \emph{convex scattering support} of the measured pattern can be expressed directly. Following \cite[Definition~2]{KS03}, let $\mathcal S_b$ be the class of compactly supported $L^2$ sources $f$ for which the outgoing solution of $(\Delta+k^2)v=f$ has far field $u_b^{s,\infty}$. With $\supp$ denoting essential support for such sources and $\conv$ denoting the convex hull, set
\[
 S_\infty=\bigcap_{f\in\mathcal S_b}\overline{\conv(\supp f)}.
\]
Rewriting \eqref{eq:1.1} as $(\Delta+k^2)u_b^s=-k^2(q_b-1)u_b$ gives $-k^2(q_b-1)u_b\in\mathcal S_b$. Since $\Omega_0$ is convex, \eqref{eq:1.5}--\eqref{eq:1.6} yield
\[
 S_\infty\subseteq\overline{\conv(\supp((q_b-1)u_b))}
 \subseteq\Omega_0\subsetneq\Omega_t,\qquad t\in\Cset\setminus\{0\}.
\]

The reference medium $q_b$ scatters nontrivially, which distinguishes \eqref{eq:1.7} from the zero far fields studied in connection with non-scattering waves and transmission eigenvalues \cite{CV26,CHLX25}, transparent potentials \cite{GN95}, and directional invisibility \cite{G15,VLLHPY16}. A related way to preserve a given far field is to perturb the total field inside a bounded region and reconstruct the potential where the resulting quotient is well defined \cite{R08}. For multipoint potentials in two and three dimensions with nonsingular interaction matrices and possibly complex couplings, a point interaction placed at a field zero can preserve a nonzero scattering amplitude \cite[\S6.2]{KN25}. In our construction, the conserved current defines a stream function with a nondegenerate local minimum at a transverse zero of the initial radial field $u_*$ in the section $\mathcal H$. For $0<t\leq1$, the multiplier in \eqref{eq:4.11} with parameters \eqref{eq:6.18} preserves the exterior field while producing a smooth nonnegative contrast whose support contains an open ball outside $\Omega_0$.

Finally, strict nesting of supports in \eqref{eq:1.6} is compatible with a sign change in the difference of the coefficients. Monotonicity results for boundary maps \cite{HPS19} and far-field operators \cite{GH18} compare families of incident or boundary data, whereas Theorem~\ref{thm:2.1} provides a local comparison for a single prescribed plane wave: sufficiently close pointwise ordered coefficients with the same far field must coincide. This accounts for the sign change in Corollary~\ref{cor:absence-order}.

The remainder of the paper is organized as follows. Section~\ref{sec:2} develops the volume-potential estimates and proves the comparison theorem. Section~\ref{sec:3} establishes a bound uniform in the angular degree to construct a radial medium with a transverse exterior zero, and introduces the local multiplier via the weighted stream function. Section~\ref{sec:4} fits a reference convex body to the stream-function level sets and uses a profile flat on $\Cset$ to obtain smooth strictly convex supports. Finally, Section~\ref{sec:5} sets up a contraction mapping that matches the prescribed geometry to the stream function of the physical field and completes the proofs of the main results.

\section{Direct estimates and ordered comparison}\label{sec:2}
In this section we establish quantitative regularity and comparison estimates for the direct scattering problem \eqref{eq:1.1}. Specifically, exterior $C^1$ control of the total field ensures that a transverse zero in a section persists under smoothing of a discontinuous coefficient, while the contraction argument in Section~\ref{sec:5} requires $C^2$ control even inside the support of the contrast.

\subsection{Volume formulation and stability}\label{sec:2.1}
Fix $B=B_L$ with $L>0$. In this subsection we allow $q\in L^\infty(\R^n;\R)$ with $q>0$ almost everywhere and $\supp(q-1)\Subset B$. We take solutions of \eqref{eq:1.1} in $H^1_{\mathrm{loc}}(\R^n)$ in the weak sense. The field spaces are complex unless otherwise indicated. Unqualified Lebesgue norms in this section are over $B$. For background on the function spaces see \cite[Chapter~1]{CC14}, and for acoustic scattering in an inhomogeneous medium see \cite[Chapter~8]{CK13}.

Put $\mu=(n-2)/2$. With $\Gamma$ denoting the Euler gamma function, the sphere has area $|\Sn^{n-1}|=2\pi^{n/2}/\Gamma(n/2)$. Let $H^{(1)}_\alpha$ and $H^{(2)}_\alpha$ be the Hankel functions of the first and second kinds of order $\alpha$, respectively. Set
\[
 \Phi_k(x)=\frac{i}{4}\left(\frac{k}{2\pi r}\right)^\mu H_\mu^{(1)}(kr),\qquad r=|x|>0.
\]
Bessel's equation gives $(\Delta+k^2)\Phi_k=0$ for $r>0$. By the recurrence
$\frac{d}{dr}(r^{-\mu}H_\mu^{(1)}(kr))=-kr^{-\mu}H_{\mu+1}^{(1)}(kr)$
and the fixed-order limits in \cite[10.2.1, 10.6.2, 10.7.1--4, 10.7.7]{DLMF}, as $r\downarrow0$,
\[
 \Phi_k(x)\sim
 \begin{cases}
  -(2\pi)^{-1}\log r,&n=2,\\
  r^{2-n}/\bigl((n-2)|\Sn^{n-1}|\bigr),&n\geq3,
 \end{cases}
 \qquad \partial_r\Phi_k(x)\sim-\frac{r^{1-n}}{|\Sn^{n-1}|}.
\]
Thus the radial flux tends to $-1$ and $r^{n-1}\Phi_k(x)\to0$. Green's formula off a shrinking ball gives $(\Delta+k^2)\Phi_k=-\delta_0$ in distributions.
For $f\in L^1(B)$, extended by zero, define almost everywhere
\[
 (Vf)(x)=k^2\int_B\Phi_k(x-y)f(y)\,dy,\qquad V_Bf=(Vf)|_B,\qquad T_qf=V_B((q-1)f).
\]
Fix $2\leq p<\infty$ with $p>n/2$ and put $p'=p/(p-1)$. Since $(n-2)p'<n$ and the planar logarithm is locally integrable to every finite power,
\begin{equation}\label{eq:2.3}
 \Phi_k\in L^{p'}_{\mathrm{loc}}(\R^n),\qquad \nabla\Phi_k\in L^1_{\mathrm{loc}}(\R^n).
\end{equation}
The exponent $p=2$ is admissible when $n=2,3$, whereas for $n\geq4$ one needs $p>n/2$ (for instance, at $n=4$ the local square integral of the fundamental solution diverges logarithmically). For $f\in L^2(B)$, local convolution with $\Phi_k$ and $\nabla\Phi_k$ gives $Vf\in H^1_{\mathrm{loc}}$. Since $(\Delta+k^2)Vf=-k^2f$, interior elliptic regularity gives $Vf\in H^2_{\mathrm{loc}}(\R^n)$.

For $\hat x\in\Sn^{n-1}$ and $y\in B$, the distance $h=|r\hat x-y|$ satisfies
$h=r-\hat x\cdot y+O(r^{-1})$ and $\partial_r h=1+O(r^{-2})$ uniformly as $r\to\infty$. The expansions for the Hankel function and its derivative \cite[10.17.2, 10.17.5, 10.17.11]{DLMF} therefore give, with
\[
 a_{n,k}=\frac{i}{4}\left(\frac{k}{2\pi}\right)^{(n-2)/2}
 \sqrt{\frac{2}{\pi k}}\,e^{-i\pi(n-1)/4},
\]
\begin{equation}\label{eq:2.3a}
 \begin{aligned}
 \Phi_k(r\hat x-y)&=r^{-(n-1)/2}e^{ikr}\bigl(a_{n,k}e^{-ik\hat x\cdot y}+O(r^{-1})\bigr),\\
 (\partial_r-ik)\Phi_k(r\hat x-y)&=O(r^{-(n+1)/2}).
 \end{aligned}
\end{equation}
Both remainders are uniform in $\hat x,y$. Integration against $k^2f$ gives the outgoing expansion and the radiation condition for $Vf$.

Although exterior Rellich uniqueness and Lippmann--Schwinger well-posedness are classical for smooth or piecewise continuous media in dimensions two and three (see e.g.\ \cite[Chapter~8]{CK13}), we need an $n$-dimensional $L^\infty$ version covering arbitrary $n\geq2$ and discontinuous auxiliary coefficients on both $C(\overline B)$ and $L^a(B)$.

\begin{lemma}\label{lem:well-posedness}
Let $w$ be an outgoing solution of $(\Delta+k^2)w=0$ on $\{|x|>R_0\}$ for some $R_0>0$. If $\norm w_{L^2(\partial B_r)}\to0$ as $r\to\infty$ (in particular, if $w$ admits the uniform far-field expansion \eqref{eq:1.3} with vanishing far-field pattern), then $w=0$ for $|x|>R_0$.

Moreover, for every $q\in L^\infty(\R^n;\R)$ with $q>0$ almost everywhere and $\supp(q-1)\Subset B=B_L$:
\begin{enumerate}[label=\textup{(\roman*)}]
\item the operator $T_q$ is compact on $C(\overline B)$ and on $L^a(B)$ for every $2\leq a<\infty$, and $I-T_q$ admits a bounded inverse on each of these spaces agreeing on common data;
\item the scattering problem \eqref{eq:1.1} with outgoing scattered field $u^s=u-u^i$ has a unique weak solution $u\in H^1_{\mathrm{loc}}(\R^n)$, which belongs to $H^2_{\mathrm{loc}}(\R^n)$ and satisfies
\begin{equation}\label{eq:2.4}
 u=u^i+V((q-1)u),\qquad u|_B=(I-T_q)^{-1}(u^i|_B).
\end{equation}
\end{enumerate}
In particular, across any smooth interface the two traces of $u$ agree, as do those of its normal derivative taken in the same direction.
\end{lemma}
\begin{proof}
We first prove the exterior Rellich assertion by spherical harmonic projection. For a spherical harmonic $Y$ of degree $m$ and unit $L^2(\Sn^{n-1})$ norm, put
\[
 w_Y(r)=\int_{\Sn^{n-1}} w(r\omega)\overline{Y(\omega)}\,dS(\omega),\qquad r>R_0.
\]
Since $r^mY(\omega)$ is harmonic, $-\Delta_{\Sn^{n-1}}Y=m(m+n-2)Y$. Projecting the Helmholtz equation gives
\[
 w_Y''+\frac{n-1}{r}w_Y'+\left(k^2-\frac{m(m+n-2)}{r^2}\right)w_Y=0,
\]
so for constants $c_1,c_2\in\mathbb C$,
\[
 w_Y(r)=r^{-\mu}\bigl(c_1 H_{m+\mu}^{(1)}(kr)+c_2 H_{m+\mu}^{(2)}(kr)\bigr).
\]
For this fixed $m$, the second Hankel function contributes a nonzero multiple of $c_2 e^{-ikr}$ to $r^{(n-1)/2}(w_Y'-ikw_Y)$ up to $O(r^{-1})$, whereas the first contributes only $O(r^{-1})$ \cite[10.17.5--6, 10.17.11--12]{DLMF}. The radiation condition gives $c_2=0$. Since $\norm w_{L^2(\partial B_r)}\to0$,
\[
 r^{(n-1)/2}|w_Y(r)|\leq\norm w_{L^2(\partial B_r)}\to0,
\]
and the nonzero leading amplitude of the first Hankel function forces $c_1=0$. The spherical harmonics span the restrictions of polynomials by the harmonic decomposition \cite[Theorem~1.1.3]{DX13}, which are dense on $\Sn^{n-1}$ by Stone--Weierstrass, so $w=0$ for $r>R_0$. In particular, if the far-field expansion \eqref{eq:1.3} holds uniformly in direction and the far-field pattern vanishes, then $\norm w_{L^2(\partial B_r)}=O(r^{-1})$; as shown above, volume potentials $Vf$ with $f\in L^1(B)$ enjoy this uniform expansion.

Now suppose $w\in H^1_{\mathrm{loc}}(\R^n)$ is outgoing and $(\Delta+k^2q)w=0$ globally. Then $\Delta w\in L^2_{\mathrm{loc}}$, so $w\in H^2_{\mathrm{loc}}$. Since $q$ is real, Green's identity gives $\operatorname{Im}\int_{\partial B_R}\overline w\,\partial_rw\,dS=0$ for $R>L$. Hence
\[
 k\norm w_{L^2(\partial B_R)}^2
 \leq \norm w_{L^2(\partial B_R)}\norm{\partial_r w-ikw}_{L^2(\partial B_R)}
 =o(1)\norm w_{L^2(\partial B_R)} ,
\]
where the last estimate uses the uniform radiation condition \eqref{eq:1.2} and $|\partial B_R|=R^{n-1}|\Sn^{n-1}|$. Since $k>0$, the sphere norm tends to zero, and the exterior argument yields $w=0$ for $|x|>L$.

For unique continuation we apply \cite[Theorem~2.4(a)]{HPS19}; see also \cite{JK85} for background on Schr\"odinger operators. A global $H^1_{\mathrm{loc}}$ solution of $(\Delta+k^2q)w=0$ vanishing on a nonempty open set $U$ vanishes identically. Indeed, exhaust $\R^n$ by balls containing a fixed ball in $U$; on each bounded Lipschitz domain in this exhaustion, the real and imaginary parts are $H^1$ solutions with a real bounded coefficient vanishing on a set of positive measure, and the cited interior unique continuation result applies on each ball for every $n\geq2$. This proves uniqueness of the outgoing homogeneous solution.

The operator $T_q$ is compact on $C(\overline B)$ and on each $L^a(B)$ with $2\leq a<\infty$. Indeed, approximating $\Phi_k$ in $L^1(B_{2L})$ by smooth kernels on $\R^n$ yields operators that map bounded sets into bounded equicontinuous families on $\overline B$, which are compact by Arzel\`a--Ascoli; by Young's inequality, the approximation error in operator norm on each space is at most $k^2\norm{q-1}_\infty$ times the $L^1(B_{2L})$ error. If $f=T_qf$ in any of these spaces, then $f\in L^2(B)$ and $w=V((q-1)f)$ satisfies
\[
 (\Delta+k^2q)w=0,\qquad w|_B=f.
\]
Since $w$ is outgoing, uniqueness gives $w=0$ and hence $f=0$. By the Fredholm alternative, $I-T_q$ admits a bounded inverse on each of these spaces, and these inverses agree on common data by uniqueness in $L^2(B)$, proving \textup{(i)}.

Solving first on $B$ and extending by the volume potential defines $u$ by \eqref{eq:2.4}. Since $u\in C(\overline B)\subset L^2(B)$, the extension solves \eqref{eq:1.1} and $u-u^i=V((q-1)u)$ is outgoing, so uniqueness identifies $u$ with the physical (outgoing) total field solving \eqref{eq:1.1}. As shown above, $Vf\in H^2_{\mathrm{loc}}(\R^n)$ for $f\in L^2(B)$, giving $u\in H^2_{\mathrm{loc}}(\R^n)$ even for discontinuous coefficients, and hence continuity of traces and normal derivatives across smooth interfaces.
\end{proof}

\begin{proposition}\label{prop:stability}
Fix $2\leq p<\infty$ with $p>n/2$, and fix a reference coefficient $q_{\mathrm{ref}}\in L^\infty(\R^n;\R)$ with $q_{\mathrm{ref}}>0$ almost everywhere and $\supp(q_{\mathrm{ref}}-1)\Subset B=B_L$.
\begin{enumerate}[label=\textup{(\roman*)}]
\item There exists an $L^p(B)$ ball $\mathcal U$ centered at $q_{\mathrm{ref}}$, relative to this coefficient class, such that for all $q\in\mathcal U$ with total field $u$,
\begin{equation}\label{eq:2.6}
 \sup_{q\in\mathcal U}\bigl(\norm{(I-T_q)^{-1}}_{2\to2}
 +\norm{(I-T_q)^{-1}}_{C\to C}+\norm{u}_{C(\overline B)}\bigr)<\infty ,
\end{equation}
where $2\to2$ and $C\to C$ denote the operator norms on $L^2(B)$ and $C(\overline B)$, respectively. Furthermore, for any $q,\tilde q\in\mathcal U$ with respective total fields $u,\tilde u$, any compact set $K\subset\R^n\setminus\overline B$, and every integer $m\geq0$,
\begin{equation}\label{eq:2.9}
 \norm{\tilde u-u}_{C^m(K)}\leq C_{K,m}\norm{\tilde q-q}_{L^p(B)},
\end{equation}
and
\begin{equation}\label{eq:2.11}
 \norm{\tilde u^{s,\infty}-u^{s,\infty}}_{C(\Sn^{n-1})}\leq C\norm{\tilde q-q}_{L^p(B)}.
\end{equation}
\item Let $K$ be a closed ball containing $B$. For every integer $j\geq0$ and every $f\in C_c^j(B)$, we have $Vf\in C^{j+1}(K)$ with
\begin{equation}\label{eq:2.13}
 \norm{Vf}_{C^{j+1}(K)}\leq C_{K,j}\norm{f}_{C^j(\R^n)}.
\end{equation}
Consequently, on any subfamily of $\mathcal U$ with uniformly bounded $C^1(\R^n)$ norms,
\begin{equation}\label{eq:2.14}
 \norm{\tilde u-u}_{C^1(K)}\leq C_K\norm{\tilde q-q}_\infty,
\end{equation}
and
\begin{equation}\label{eq:2.15}
 \norm{\tilde u-u}_{C^2(K)}\leq C_K\norm{\tilde q-q}_{C^1(\R^n)}.
\end{equation}
In addition, if $q$ is smooth then $u\in C^\infty(\R^n)$.
\end{enumerate}
For fixed $n,k,d,B,p$, and $q_{\mathrm{ref}}$, all constants above are uniform on $\mathcal U$, with dependence on $K,m,j$ as indicated; in \eqref{eq:2.14}--\eqref{eq:2.15} they may also depend on the $C^1$ bound of the subfamily.
\end{proposition}
\begin{proof}
\textup{(i)} On $C(\overline B)$ we apply H\"older's inequality in the integral defining $T_q-T_{\tilde q}$. For $g\in L^2(B)$, put $\ell_p=2p/(p+2)\geq1$; then
\[
 \norm{(q-\tilde q)g}_{\ell_p}\leq\norm{q-\tilde q}_p\norm g_2,
 \qquad \frac1{\ell_p}+\frac1{p'}=1+\frac12.
\]
Young's inequality with the kernel restricted to $B_{2L}$ gives the same operator bound on $L^2(B)$, namely
\begin{equation}\label{eq:2.5}
 \max_{X\in\{C(\overline B),L^2(B)\}}\norm{T_q-T_{\tilde q}}_{X\to X}
 \leq k^2\norm{\Phi_k}_{L^{p'}(B_{2L})}\norm{q-\tilde q}_{L^p(B)}.
\end{equation}
Write $R_{\mathrm{ref}}=(I-T_{q_{\mathrm{ref}}})^{-1}$ on either space and factor
\[
 I-T_q=(I-T_{q_{\mathrm{ref}}})\bigl[I-R_{\mathrm{ref}}(T_q-T_{q_{\mathrm{ref}}})\bigr].
\]
By \eqref{eq:2.5} we may choose an $L^p(B)$ ball $\mathcal U$ about $q_{\mathrm{ref}}$, relative to this class, such that
\[
 \norm{R_{\mathrm{ref}}(T_q-T_{q_{\mathrm{ref}}})}_{X\to X}<\frac12,
 \qquad q\in\mathcal U,\quad X\in\{C(\overline B),L^2(B)\}.
\]
The Neumann series bounds each inverse by $2\norm{R_{\mathrm{ref}}}_{X\to X}$. Since $|u^i|=1$, \eqref{eq:2.4} yields \eqref{eq:2.6}.

For any two coefficients $q,\tilde q$ in the class, let $u,\tilde u$ be their total fields for the same incident wave and set
\[
 w=\tilde u-u,\qquad f_q=(q-1)u,\qquad f_{\tilde q}=(\tilde q-1)\tilde u.
\]
Subtracting the two volume equations \eqref{eq:2.4} gives
\begin{subequations}\label{eq:2.7}
\begin{align}
 w|_B&=(I-T_q)^{-1}(T_{\tilde q}-T_q)(\tilde u|_B),\label{eq:2.7a}\\
 w&=V(f_{\tilde q}-f_q),\label{eq:2.7b}\\
 f_{\tilde q}-f_q&=(\tilde q-q)\tilde u+(q-1)w.\label{eq:2.7c}
\end{align}
\end{subequations}
When $q,\tilde q\in\mathcal U$, \eqref{eq:2.7a} and \eqref{eq:2.5}--\eqref{eq:2.6} bound $\norm w_{C(\overline B)}$ by $C\norm{\tilde q-q}_p$. Since $\norm{q-1}_p$ is uniformly bounded on $\mathcal U$, \eqref{eq:2.7c} gives
\begin{equation}\label{eq:2.8}
 \norm{w}_{C(\overline B)}+\norm{f_{\tilde q}-f_q}_{L^p(B)}
 \leq C\norm{\tilde q-q}_{L^p(B)} .
\end{equation}
For a compact set $K\subset\R^n\setminus\overline B$, all derivatives of $\Phi_k(x-y)$ are bounded on $K\times B$. Differentiating under the integral and using $\norm{f_{\tilde q}-f_q}_1\leq |B|^{1-1/p}\norm{f_{\tilde q}-f_q}_p$ yields \eqref{eq:2.9}, which bounds all ambient derivatives through order $m$ on $K$ and thus controls restrictions to planar sections. Likewise, the outgoing expansion \eqref{eq:2.3a} gives
\[
 u^{s,\infty}(\hat x;k,d)=k^2a_{n,k}\int_B e^{-ik\hat x\cdot y}f_q(y)\,dy,
\]
and the same $L^1$ bound yields \eqref{eq:2.11}.

\textup{(ii)} Let $K$ be a closed ball containing $B$. For $f\in L^p(B)$, H\"older's inequality and continuity of translations of $\Phi_k$ in local $L^{p'}$ give, by \eqref{eq:2.3},
\begin{equation}\label{eq:2.12}
 \norm{Vf}_{C(K)}\leq C_K\norm{f}_{L^p(B)}.
\end{equation}
For an integer $j\geq0$ and $f\in C_c^j(B)$, the zero extension belongs to $C^j(\R^n)$, and in distributions,
\[
 \partial_i\partial^\alpha Vf=k^2(\partial_i\Phi_k)*(\partial^\alpha f),\qquad |\alpha|\leq j,\quad 1\leq i\leq n.
\]
The right side is continuous by local $L^1$ translation continuity of $\partial_i\Phi_k$, and its bound on $K$ uses only the integral of $|\partial_i\Phi_k|$ over a ball containing all $x-y$ with $x\in K$, $y\in B$. Together with \eqref{eq:2.12} and $\norm{f}_{L^p(B)}\leq |B|^{1/p}\norm{f}_\infty$, this gives \eqref{eq:2.13}.

Now restrict $q,\tilde q$ to a subfamily of $\mathcal U$ with uniformly bounded $C^1(\R^n)$ norms. By \eqref{eq:2.6}, $f_q\in C_c(B)$ is uniformly bounded, so \eqref{eq:2.4} and \eqref{eq:2.13} give a uniform $C^1(K)$ bound for $u$. Equations \eqref{eq:2.8} and \eqref{eq:2.12} imply $\norm w_{C(K)}\leq C_K\norm{\tilde q-q}_\infty$. Substituting into \eqref{eq:2.7c} gives
\[
 \norm{f_{\tilde q}-f_q}_{C(\R^n)}
 \leq \norm{\tilde q-q}_\infty\norm{\tilde u}_{C(K)}+\norm{q-1}_\infty\norm w_{C(K)}
 \leq C_K\norm{\tilde q-q}_\infty.
\]
Applying \eqref{eq:2.13} with $j=0$ to this source difference yields \eqref{eq:2.14}. Taking unqualified $C^1$ norms over $\R^n$, we obtain by the product rule and \eqref{eq:2.14}
\[
 \begin{aligned}
 \norm{f_{\tilde q}-f_q}_{C^1}
 &\leq C\bigl(\norm{\tilde q-q}_{C^1}\norm{\tilde u}_{C^1(K)}+\norm{q-1}_{C^1}\norm w_{C^1(K)}\bigr)\\
 &\leq C_K\norm{\tilde q-q}_{C^1}.
 \end{aligned}
\]
Applying \eqref{eq:2.13} with $j=1$ gives \eqref{eq:2.15}. Finally, iterating \eqref{eq:2.13} in \eqref{eq:2.4} gives $C^\infty$ regularity whenever $q$ is smooth.
\end{proof}

\subsection{An obstruction to ordered nonuniqueness}\label{sec:2.2}
We now fix a reference coefficient $q$ and compare its total field with that of a pointwise ordered perturbation. The comparison uses two norms of the volume resolvent. Put
\[
 p_0=\max\{2,n/2\},\qquad s=\frac{2p_0}{p_0-1},\qquad s'=\frac{s}{s-1},
\]
\[
 A_q=(I-T_q)^{-1}V_B,\qquad M_q=\norm{A_q}_{L^2(B)\to L^2(B)},\qquad
 N_q=\norm{A_q}_{L^{s'}(B)\to L^s(B)}.
\]
We take the inverse on the target space in each norm. Young's inequality gives
\[
 M_q\leq k^2\norm{\Phi_k}_{L^1(B_{2L})}\norm{(I-T_q)^{-1}}_{2\to2},
\]
so \eqref{eq:2.6} bounds $M_q$ uniformly near any fixed reference coefficient.

To prove $N_q<\infty$, it suffices to bound $V_B:L^{s'}(B)\to L^s(B)$, since $I-T_q$ is invertible on $L^s(B)$. For $n=2,3$, we have $s=4$, and Young's inequality with $\Phi_k\in L^2(B_{2L})$ gives the required $L^{4/3}\to L^4$ bound. For $n\geq4$, $p_0=n/2$ is the endpoint excluded in \eqref{eq:2.3} for $p$, and $s=2n/(n-2)$. We use instead
\[
 |\Phi_k(x-y)|\leq C|x-y|^{2-n},\qquad x,y\in B,\quad x\neq y.
\]
Extend $f,g\in L^{s'}(B)$ by zero. The Hardy--Littlewood--Sobolev inequality \cite[arXiv v3, Theorem~2.1]{FL12} applies with kernel exponent $\lambda=n-2\in(0,n)$ and $2n/(2n-\lambda)=2n/(n+2)=s'$. Hence
\[
 \left|\int_B \overline{g(x)}\,(V_Bf)(x)\,dx\right|
 \leq C\iint_{B\times B}\frac{|g(x)|\,|f(y)|}{|x-y|^{n-2}}\,dx\,dy
 \leq C'\norm g_{s'}\norm f_{s'}.
\]
Duality gives $\norm{V_Bf}_s\leq C'\norm f_{s'}$ also for $n\geq4$.

The two resolvent norms give alternative smallness conditions for the same comparison.
\begin{theorem}\label{thm:2.1}
Let $q$ and $\tilde q$ be real smooth positive coefficients whose contrasts are compactly supported in $B$. Suppose that
\[
 q\leq\tilde q\qquad\text{or}\qquad\tilde q\leq q\quad\text{in }\R^n.
\]
Let $u$ and $\tilde u$ be the respective total fields for the same prescribed incident plane wave. Set $b=|\tilde q-q|$. If
\begin{equation}\label{eq:2.17}
 \min\bigl\{M_q\norm b_\infty,\ N_q\norm b_{L^{p_0}(B)}\bigr\}<1
\end{equation}
and $\tilde u^{s,\infty}=u^{s,\infty}$ on $\Sn^{n-1}$, then $\tilde q=q$.
\end{theorem}
\begin{proof}
Set $w=\tilde u-u$. The incident waves cancel, so $w$ is outgoing with zero far field. Rellich's lemma gives $w=0$ in $\R^n\setminus\overline B$. By smoothness, with $\nu$ the outer unit normal to $\partial B$,
\begin{equation}\label{eq:2.18}
 w|_{\partial B}=0,\qquad \partial_\nu w|_{\partial B}=0.
\end{equation}
The field difference satisfies $(\Delta+k^2q)w=-k^2(\tilde q-q)\tilde u$. Since $q$ is real, $(\Delta+k^2q)\overline u=0$. Green's identity and \eqref{eq:2.18} give
\[
 \begin{aligned}
 -k^2\int_B(\tilde q-q)\tilde u\overline u\,dx
 &=\int_B(\overline u\Delta w-w\Delta\overline u)\,dx\\
 &=\int_{\partial B}(\overline u\partial_\nu w-w\partial_\nu\overline u)\,dS=0.
 \end{aligned}
\]
The order assumption gives $\tilde q-q=b$ throughout $B$ or $\tilde q-q=-b$ throughout $B$. Thus
\begin{equation}\label{eq:2.19}
 \int_B b\tilde u\overline u\,dx=0.
\end{equation}
Substitute $u=\tilde u-w$ in \eqref{eq:2.19} and apply Cauchy--Schwarz:
\begin{equation}\label{eq:2.20}
 \norm{\sqrt b\,\tilde u}_2^2=\left|\int_B b\tilde u\overline w\,dx\right| \leq\norm{\sqrt b\,\tilde u}_2\norm{\sqrt b\,w}_2.
\end{equation}
Subtracting the volume equations \eqref{eq:2.4} gives $(I-T_q)(w|_B)=(T_{\tilde q}-T_q)(\tilde u|_B)=V_B((\tilde q-q)\tilde u)$, so $w|_B=A_q((\tilde q-q)\tilde u)$. The $L^2$ resolvent estimate gives
\begin{equation}\label{eq:2.21}
 \norm{\sqrt b\,w}_2\leq\norm b_\infty^{1/2}\norm w_2 \leq M_q\norm b_\infty^{1/2}\norm{b\tilde u}_2 \leq M_q\norm b_\infty\norm{\sqrt b\,\tilde u}_2.
\end{equation}
Alternatively, $1/2=1/(2p_0)+1/s$ and $1/s'=1/(2p_0)+1/2$. Applying H\"older's inequality to both products with $\sqrt b$ gives
\begin{equation}\label{eq:2.22}
 \norm{\sqrt b\,w}_2\leq\norm{\sqrt b}_{2p_0}\norm w_s
 \leq N_q\norm{\sqrt b}_{2p_0}\norm{b\tilde u}_{s'}
 \leq N_q\norm b_{p_0}\norm{\sqrt b\,\tilde u}_2 .
\end{equation}
Combining \eqref{eq:2.20}--\eqref{eq:2.22},
\[
 \norm{\sqrt b\,\tilde u}_2^2\leq\min\{M_q\norm b_\infty,N_q\norm b_{p_0}\}\norm{\sqrt b\,\tilde u}_2^2.
\]
By \eqref{eq:2.17}, $\sqrt b\,\tilde u=0$ almost everywhere and hence everywhere by continuity. If $b$ were positive at some point, $\tilde u$ would vanish on an open ball. Unique continuation for $(\Delta+k^2\tilde q)\tilde u=0$ would give $\tilde u=0$ throughout $\R^n$, contradicting
\[
 \tilde u(x)=e^{ikd\cdot x}+O(|x|^{-(n-1)/2})\qquad (|x|\to\infty).
\]
Hence $b=0$.
\end{proof}
\begin{remark}
The smallness condition \eqref{eq:2.17} restricts only the difference $\tilde q-q$: the reference contrast $q-1$ need not be small, though $M_q$ and $N_q$ depend on $q$, $k$, and $B$. Moreover, nonnegativity of both contrasts does not by itself imply the pointwise order assumed in Theorem~\ref{thm:2.1}.
\end{remark}

\section{Transverse exterior zeros and the stream-function multiplier}\label{sec:3}
We first construct a radial medium whose total field has a transverse zero outside the support of the contrast. At this zero the stream function introduced in Section~\ref{sec:3.2} has a nondegenerate minimum, by \eqref{eq:4.6}. We use its level sets to modify the contrast locally without changing the exterior scattered field.

\subsection{A radial medium with a transverse exterior zero}\label{sec:3.1}

For any $x\in\R^n$, put
\[
 z=x\cdot d,\qquad \rho=|x-zd|\geq0\quad(n\geq3).
\]
When $n\geq3$, identify the unit sphere in the $(n-1)$-dimensional hyperplane $d^\perp$ with $\Sn^{n-2}:=d^\perp\cap\Sn^{n-1}$; then every $x\in\R^n$ decomposes as
\[
 x=\rho\omega+zd,
\]
where $\omega=(x-zd)/\rho\in\Sn^{n-2}$ if $\rho>0$, and $\omega\in\Sn^{n-2}$ may be chosen arbitrarily on the incident axis $\{\rho=0\}=\R d$. Define the section map and its image by
\[
 \Pi x=\begin{cases}x,&n=2,\\(\rho,z),&n\geq3,\end{cases}
 \qquad
 \mathcal H=\Pi(\R^n)=\begin{cases}\R^2,&n=2,\\{}[0,\infty)\times\R,&n\geq3.\end{cases}
\]
For $n\geq3$, we use the same symbol for an axisymmetric scalar function and its meridian profile $(\rho,z)\mapsto\rho e_\perp+zd$ for any fixed unit vector $e_\perp\in d^\perp$. In dimension two, we fix the positively oriented orthonormal basis $(e_\perp,d)$ of $\R^2$ and set $\rho=x\cdot e_\perp\in\R$; because $(e_\perp,d)$ is positively oriented and orthonormal, the section Jacobian determinant
\begin{equation}\label{eq:3.2}
 D_u=\det D(u_R,u_I)=\partial_1u_R\partial_2u_I-\partial_2u_R\partial_1u_I
\end{equation}
of a complex field $u=u_R+iu_I$ agrees in the standard coordinates $x=(x_1,x_2)$ and in $(\rho,z)$. A point $a\in\interior\mathcal H$ is a transverse zero if
\[
 u(a)=0,\qquad D_u(a)\neq0.
\]
The next theorem constructs the initial radial medium and field.
\begin{theorem}\label{thm:3.1}
For every prescribed $n,k$ and $d$, there exist $R_*>0$ and a radial coefficient
\[
 q_*\in C^\infty(\R^n;\R),\qquad q_*\geq1,
\]
such that
$G(q_*)=B_{R_*}$.
The corresponding total field $u_*$ has a transverse zero $a\in\interior\mathcal H$ satisfying
$|a|>R_*$.
For $n\geq3$, rotation of the section zero about the incident axis produces an $(n-2)$-sphere of zeros. Moreover,
$u_*^{s,\infty}\not\equiv0$.
\end{theorem}

By spatial rescaling, we reduce the construction to wavenumber one: if $q_1$ is a smooth radial coefficient with $G(q_1)=B_\sigma$ whose total field $u_1$ at wavenumber $1$ has a transverse section zero $a_1\in\interior\mathcal H$ with $|a_1|>\sigma$ and $u_1^{s,\infty}\not\equiv0$, then
\begin{equation}\label{eq:3.3}
 q_*(x)=q_1(kx),\qquad u_*(x)=u_1(kx),\qquad R_*=\frac\sigma k,\qquad a=\frac{a_1}{k}
\end{equation}
fulfills the conclusions of Theorem~\ref{thm:3.1} at wavenumber $k$. Throughout the remainder of this subsection we therefore work under the normalized convention
\[
 k=1,\qquad r=|x|,\qquad z=x\cdot d,\qquad u^i(x)=e^{iz}=e^{id\cdot x}.
\]
Writing $\mathbf1_E$ for the indicator of a set $E$, consider the coefficient
\[
 Q_{\sigma,\alpha}(x)=1+\left(\frac{\alpha^2}{\sigma^2}-1\right)\mathbf1_{\{r<\sigma\}},
\]
where $\alpha>\sigma>0$. For each fixed pair $(\sigma,\alpha)$ this is a bounded positive coefficient with contrast supported in $\overline B_\sigma\Subset B_{2\sigma}$. Lemma~\ref{lem:well-posedness} therefore gives a unique total field for the incident wave $e^{iz}$ at wavenumber one. For any radial coefficient the field is invariant under orthogonal transformations fixing $d$, since they preserve the scattering problem. Let $J_p,Y_p$ denote the Bessel functions of the first and second kinds of order $p$, respectively. As in Section~\ref{sec:2.1}, put $\mu=(n-2)/2$ and $c_\mu=2^\mu\Gamma(\mu+1)$. For integral $m\geq0$ and $s>0$ set
\[
 (\mathcal J_m,\mathcal Y_m)(s)=c_\mu s^{-\mu}(J_{\mu+m},Y_{\mu+m})(s),
 \qquad \mathcal H_m=\mathcal J_m+i\mathcal Y_m .
\]
Thus $\mathcal J_0(0)=1$ by continuous extension. These are the usual cylindrical functions for $n=2$ and spherical functions for $n=3$ \cite[10.2.2--3, 10.4.3, 10.47.3--5]{DLMF}. For $F=\mathcal J,\mathcal Y$ or $\mathcal H$, Bessel's equation and the recurrences \cite[10.2.1, 10.6.1--2]{DLMF} give
\begin{equation}\label{eq:3.4}
 F_m''+\frac{n-1}{s}F_m'+\left(1-\frac{m(m+n-2)}{s^2}\right)F_m=0,\qquad s>0,
\end{equation}
and
\begin{equation}\label{eq:3.5}
 \begin{aligned}
 sF_m'(s)&=mF_m(s)-sF_{m+1}(s)\quad(m\geq0),\\
 sF_m'(s)&=sF_{m-1}(s)-(m+n-2)F_m(s)\quad(m\geq1).
 \end{aligned}
\end{equation}
We use fixed-order asymptotics only for individual modes. The recurrences give the bounds uniform in $m$ needed for summation.

\begin{lemma}\label{lem:monopole}
For every sufficiently small $\sigma>0$, there exists $\alpha_\sigma>\sigma$ such that the total field $v_\sigma$ for $Q_{\sigma,\alpha_\sigma}$ at wavenumber one and incident wave $e^{iz}$ satisfies
\begin{equation}\label{eq:3.17}
 \norm{v_\sigma-v_{\mathrm{lim}}}_{C^1(\mathcal A)}=O_{\mathcal A}(\sigma^n),\qquad v_{\mathrm{lim}}(x)=e^{iz}-\mathcal H_0(r),
\end{equation}
as $\sigma\downarrow0$ on every fixed compact annulus $\mathcal A$ centered at the origin with positive inner radius. The same bound holds in each fixed $C^j$ norm with a constant allowed to depend on $j,\mathcal A,n$.
\end{lemma}
\begin{proof}
We divide the proof into five steps. First, we establish uniform small-argument bounds for $\mathcal J_m$ and compare the interior logarithmic derivatives $\Lambda_m$ with $\Lambda_0$ (Step~1). Second, we tune $\alpha_\sigma$ so that the degree-$0$ scattered mode matches the unit monopole $-\mathcal H_0$ (Step~2). Third, we project the incident wave and total field onto spherical harmonics and match traces across $r=\sigma$ to obtain closed-form scattering coefficients $A_{m,\sigma}$ and verify $A_{0,\sigma}=-1$ (Step~3). Fourth, we combine Steps~1 and~3 to prove super-exponential decay of $|A_{m,\sigma}|$ uniformly in $m\geq1$ (Step~4). Finally, we sum the higher-degree modes on an enlarged annulus and upgrade the $L^2$ bound to all $C^j$ norms via a spherical mean reproducing kernel (Step~5).

\medskip\noindent\textbf{Step 1.} We establish the uniform small-argument bounds \eqref{eq:3.6} for $\mathcal J_m$ and prove the comparison \eqref{eq:3.8} for the interior logarithmic derivatives on $(0,r_J)$.

For angular degree $m\geq0$, separation of variables gives an interior regular radial solution proportional to
$\mathcal J_m(\alpha r/\sigma)$.
Where $\mathcal J_m(\alpha)\ne0$, its logarithmic derivative at $r=\sigma$, multiplied by $\sigma$, is
\[
 \Lambda_m(\alpha)=\frac{\alpha\mathcal J_m'(\alpha)}{\mathcal J_m(\alpha)}.
\]
Let $r_J$ be the first positive zero of $\mathcal J_0$. It exists since $\mathcal J_0(0)=1$ and $\mathcal J_0(\ell\pi+\mu\pi/2+\pi/4)$ has sign $(-1)^\ell$ for all sufficiently large integers $\ell$ \cite[10.17.2--3]{DLMF}. On $(0,r_J)$ every $\mathcal J_m$ is positive. Indeed, positivity propagates from order $p=\mu$ to each successive order by
$(s^{p+1}J_{p+1}(s))'=s^{p+1}J_p(s)$ and the zero limit of the primitive at $0$.
For $0<s\leq1$ the alternating series \cite[10.2.2]{DLMF} gives, simultaneously for all $m$,
\begin{equation}\label{eq:3.6}
 a_ms^m\left(1-\frac{s^2}{2(2m+n)}\right)\leq\mathcal J_m(s)\leq a_ms^m,
\end{equation}
where
\[
 a_m=\frac{\Gamma(\mu+1)}{2^m\Gamma(\mu+m+1)}\leq\frac{1}{2^m m!}.
\]
Indeed, the ratio of successive absolute terms at indices $j,j+1$ is $s^2/[2(j+1)(2m+n+2j)]$.

For $0<s<r_J$ put $R_m(s)=m-\Lambda_m(s)=s\mathcal J_{m+1}(s)/\mathcal J_m(s)>0$.
The radial equation \eqref{eq:3.4} gives $s\Lambda_m'=m(m+n-2)-s^2-(n-2)\Lambda_m-\Lambda_m^2$. Substitution of $\Lambda_m=m-R_m$ and the identity $a_{m+1}/a_m=1/(2m+n)$ give
\begin{equation}\label{eq:3.7}
 sR_m'=s^2-(2m+n-2)R_m+R_m^2,\qquad
 R_m(s)\sim s^2/(2m+n).
\end{equation}
For each $m\geq1$, $R_m<R_0$ in a small neighborhood of $0$ (which may depend on $m$). At any first crossing $s_0\in(0,r_J)$ with $R_m(s_0)=R_0(s_0)$, we would have $(R_m-R_0)'(s_0)\geq0$, whereas \eqref{eq:3.7} gives $s_0(R_m-R_0)'(s_0)=-2mR_0(s_0)<0$, a contradiction. Thus \eqref{eq:3.8} holds throughout $(0,r_J)$ for every $m\geq1$:
\begin{equation}\label{eq:3.8}
 m+\Lambda_0(s)<\Lambda_m(s)<m\qquad(0<s<r_J).
\end{equation}

\medskip\noindent\textbf{Step 2.} We tune the monopole parameter $\alpha_\sigma\in(\sigma,A_n)$ so that $\Lambda_0(\alpha_\sigma)=\beta(\sigma)$.

Integrating \eqref{eq:3.4} for $m=0$ and using $\mathcal J_0'(s)=O(s)$ at zero, we obtain
\[
 s^{n-1}\mathcal J_0'(s)=-\int_0^s t^{n-1}\mathcal J_0(t)\,dt<0\qquad(0<s\leq r_J).
\]
Hence $\Lambda_0(s)\to-\infty$ as $s\uparrow r_J$.
Take $A_2=1$, $A_3=5/3$ and for $n\geq4$ choose $0<A_n<r_J$ with $\Lambda_0(A_n)<-(n-2)$. We solve
\begin{equation}\label{eq:3.9}
 \Lambda_0(\alpha_\sigma)=\beta(\sigma),\qquad
 \beta(\sigma)=\frac{\sigma\mathcal Y_0'(\sigma)}{\mathcal Y_0(\sigma)}
 =-\frac{\sigma\mathcal Y_1(\sigma)}{\mathcal Y_0(\sigma)}.
\end{equation}
In every dimension $\Lambda_0(\sigma)\sim-\sigma^2/n$. At the two fixed orders $\mu$ and $\mu+1$, the small-argument limits \cite[10.7.1--4]{DLMF} give, as $\sigma\downarrow0$,
\[
 \mathcal Y_0(\sigma)\sim
 \begin{cases}
 (2/\pi)\log\sigma,&n=2,\\
 -\dfrac{2c_\mu^2}{\pi(n-2)}\sigma^{2-n},&n\geq3,
 \end{cases}
 \qquad \mathcal Y_1(\sigma)\sim-\frac{2c_\mu^2}{\pi}\sigma^{1-n}.
\]
Thus $\mathcal Y_0(\sigma)\ne0$ for small $\sigma$. In the plane, $\beta(\sigma)\sim1/\log\sigma$ is negative with $|\beta(\sigma)|/\sigma^2\to\infty$, and \eqref{eq:3.6} ensures $1<r_J$. Hence for small $\sigma$,
\begin{equation}\label{eq:3.10}
 \Lambda_0(1)<\beta(\sigma)<\Lambda_0(\sigma).
\end{equation}
For $n\geq3$, \eqref{eq:3.9} gives $\beta(\sigma)\to-(n-2)$. In dimension three, $g_0(s)=s\mathcal J_0(s)$ solves $g_0''+g_0=0$ with $g_0(0)=0$ and $g_0'(0)=1$. Thus $g_0(s)=\sin s$, $r_J=\pi$ and $\Lambda_0(5/3)=(5/3)\cot(5/3)-1<-1$. Therefore
\begin{equation}\label{eq:3.11}
 \Lambda_0(A_n)<\beta(\sigma)<\Lambda_0(\sigma)\qquad(n\geq3).
\end{equation}
By \eqref{eq:3.10}--\eqref{eq:3.11} and continuity of $\Lambda_0$ on $(0,r_J)$, we may fix any solution $\alpha_\sigma\in(\sigma,A_n)$, independently of the observation annulus.

\medskip\noindent\textbf{Step 3.} We decompose the incident wave $e^{iz}$ and total field $v_\sigma$ into spherical harmonics and match traces across $r=\sigma$ to express each scattering coefficient $A_{m,\sigma}$ explicitly and verify $A_{0,\sigma}=-1$.

Write $\hat x=x/r$, $\cos\phi=d\cdot\hat x$, and write $d\bar S=dS/|\Sn^{n-1}|$ for the normalized surface measure on $\Sn^{n-1}$. Let $h_m$ be the dimension of the degree-$m$ spherical harmonic space. Choose a real orthonormal basis $(Y_{mj})_{1\leq j\leq h_m}$ of the degree-$m$ spherical harmonics in $L^2(\bar S)$. These spaces are mutually orthogonal and span the polynomial restrictions, hence form a complete system by polynomial density. Their dimensions are
\[
 h_m=\binom{m+n-1}{n-1}-\binom{m+n-3}{n-1}\leq C_n(m+1)^{n-2},
\]
with the second term taken as zero for $m<2$; see \cite[Thms.~1.1.2--1.1.3, Cor.~1.1.4]{DX13}. In particular, $h_m=2$ for $n=2$ and $m\geq1$. Applying the polar Laplacian to $r^mY_{mj}(\hat x)$ gives $-\Delta_{\Sn^{n-1}}Y_{mj}=m(m+n-2)Y_{mj}$. Set
\[
 b_m(\phi)=i^m\sum_{j=1}^{h_m}Y_{mj}(d)Y_{mj}(\hat x).
\]
Joint orthogonal transformations of $d,\hat x$ merely change the orthonormal basis \cite[Thm.~1.1.7]{DX13}. Hence $\sum_jY_{mj}(d)^2$ is constant and equals $h_m$ by integration. Thus $b_0=1$, $\norm{b_m}_\infty\leq h_m$ and $\norm{b_m}_{L^2(\bar S)}^2=h_m$.

To compute the incident projection, note that $\int_{\Sn^{n-1}}e^{ix\cdot\omega}\,d\bar S(\omega)=\mathcal J_0(r)$: the integral is a radial solution of $(\Delta+1)v=0$ with value one at zero, and $\mathcal Y_0$ is singular there. For the harmonic homogeneous extension $P_m$ of $Y_{mj}$ and a smooth radial function $f(r)$,
\[
 P_m(\partial_x) f(r)=P_m(x)(r^{-1}\partial_r)^m f(r),
\]
since all terms with contracted derivative indices vanish because the symmetric coefficient tensor of $P_m$ is trace-free. The recurrence \eqref{eq:3.5} gives $(r^{-1}\partial_r)^m\mathcal J_0=(-1)^m r^{-m}\mathcal J_m$. Differentiating the spherical integral at $x=rd$ now gives
\[
 \int_{\Sn^{n-1}}e^{ir d\cdot\omega}Y_{mj}(\omega)\,d\bar S(\omega)
 =i^{-m}\left.P_m(\partial_x)\mathcal J_0(|x|)\right|_{x=rd}
 =i^mY_{mj}(d)\mathcal J_m(r),
\]
so the degree-$m$ projection of $e^{iz}$ is $b_m(\phi)\mathcal J_m(r)$.

We next match each spherical harmonic projection of $v_\sigma$ at $r=\sigma$. Fix $m,j$ and put $f(r)=\int_{\Sn^{n-1}}v_\sigma(r\omega)Y_{mj}(\omega)\,d\bar S(\omega)$. Projection of the equation gives, in distributions on $(0,\infty)$,
\[
 (r^{n-1}f')'=\bigl(m(m+n-2)r^{n-3}-r^{n-1}Q_{\sigma,\alpha_\sigma}(r)\bigr)f.
\]
Since $v_\sigma\in H^2_{\rm loc}(\R^n)$, the projection belongs to $H^2$ on a small interval about $r=\sigma$, so both $f$ and $f'$ are continuous at $r=\sigma$. Boundedness at the origin, from the inverse on $C(\overline B)$ in \eqref{eq:2.4}, excludes $\mathcal Y_m$ on $(0,\sigma)$. For $r>\sigma$, the scattered part of $f$ is a multiple of $\mathcal H_m$: for each fixed $m$, the large-argument expansions \cite[10.17.3--6]{DLMF} and \eqref{eq:3.5} yield
\[
 \begin{aligned}
 \mathcal H_m(r)&=c_\mu\sqrt{2/\pi}\,r^{-(n-1)/2}
 e^{i(r-(\mu+m)\pi/2-\pi/4)}(1+O_m(r^{-1})),\\
 \mathcal H_m'(r)&=i\mathcal H_m(r)+O_m(r^{-(n+1)/2}).
 \end{aligned}
\]
The conjugate solution has the opposite sign in the derivative formula and cannot occur under the projected radiation condition.

Write $I_{mj}=i^mY_{mj}(d)$ and $\Lambda_m=\Lambda_m(\alpha_\sigma)$. For constants $B_{mj},E_{mj}$ we have
\[
 f(r)=\begin{cases}
 E_{mj}\mathcal J_m(\alpha_\sigma r/\sigma),&0<r<\sigma,\\
 I_{mj}\mathcal J_m(r)+B_{mj}\mathcal H_m(r),&r>\sigma.
 \end{cases}
\]
Since $\mathcal J_m(\alpha_\sigma)>0$, the interior solution gives $\sigma f'(\sigma)=\Lambda_m f(\sigma)$. Define the two real quantities
\[
 N_m=\sigma\mathcal J_m'(\sigma)-\Lambda_m\mathcal J_m(\sigma),\qquad
 D_m=\sigma\mathcal Y_m'(\sigma)-\Lambda_m\mathcal Y_m(\sigma).
\]
The exterior traces then give
\[
 I_{mj}N_m+B_{mj}(N_m+iD_m)=0.
\]
The scaled Wronskian \cite[10.5.2]{DLMF} satisfies $\mathcal J_m(s)\mathcal Y_m'(s)-\mathcal J_m'(s)\mathcal Y_m(s)=2c_\mu^2/(\pi s^{n-1})$, so $\mathcal J_m(\sigma)D_m-\mathcal Y_m(\sigma)N_m=2c_\mu^2\sigma^{2-n}/\pi>0$. Since $N_m,D_m$ are real, $N_m+iD_m\ne0$. Hence $B_{mj}=I_{mj}A_{m,\sigma}$, even when $I_{mj}=0$, with
\begin{equation}\label{eq:3.13}
 A_{m,\sigma}=-\frac{N_m}{N_m+iD_m}.
\end{equation}
The degree-$m$ scattered projection is $b_m(\phi)A_{m,\sigma}\mathcal H_m(r)$. Our choice \eqref{eq:3.9} gives $D_0=0$, hence
\begin{equation}\label{eq:3.14}
 A_{0,\sigma}=-1.
\end{equation}

\medskip\noindent\textbf{Step 4.} We combine \eqref{eq:3.6} and \eqref{eq:3.8} to bound $|A_{m,\sigma}|$ uniformly across all higher modes $m\geq1$.

Set $Z_m=-\mathcal Y_m(\sigma)$. By the fixed-order limits at orders $\mu,\mu+1$, there are $b_n^*>0$ and $\sigma_n\in(0,1/4]$ such that for all $0<\sigma\leq\sigma_n$ the tuning above is possible and
\[
 0<Z_0\leq Z_1,\quad Z_1\geq b_n^*\sigma^{1-n},\quad
 |\beta(\sigma)+n-2|\leq1/4 .
\]
Indeed $\sigma^{n-1}Z_1\to 2c_\mu^2/\pi$, so we can take $b_n^*=c_\mu^2/\pi$, and $Z_0/Z_1\to0$ even in dimension two, where $Z_0$ grows logarithmically. If $0<Z_{m-1}\leq Z_m$ and $m\geq1$, \eqref{eq:3.5} gives
\[
 Z_{m+1}=\frac{2m+n-2}{\sigma}Z_m-Z_{m-1}\geq\frac m\sigma Z_m\geq Z_m .
\]
Consequently $Z_m\geq b_n^*(m-1)!\,\sigma^{-(m+n-2)}$ for $m\geq1$. By \eqref{eq:3.8} and \eqref{eq:3.9}, $m+\beta(\sigma)<\Lambda_m<m$. The lower bound on $\Lambda_m$ and \eqref{eq:3.5} give
\[
 \begin{aligned}
 D_m&=(m+n-2+\Lambda_m)Z_m-\sigma Z_{m-1}\\
 &\geq(2m-1/4-\sigma)Z_m\geq mZ_m\geq b_n^*m!\,\sigma^{-(m+n-2)} .
 \end{aligned}
\]
For the numerator, $0<m-\Lambda_m<-\beta(\sigma)\leq n-2+1/4$. By \eqref{eq:3.6},
\[
 \begin{aligned}
 |N_m|&=\left|(m-\Lambda_m)\mathcal J_m(\sigma)-\sigma\mathcal J_{m+1}(\sigma)\right|\\
 &\leq\left(n-2+\tfrac14+\frac{\sigma^2}{2(m+1)}\right)\frac{(\sigma/2)^m}{m!}.
 \end{aligned}
\]
Thus \eqref{eq:3.13} yields the simultaneous estimate with $C_n=n/b_n^*$:
\begin{equation}\label{eq:3.16}
 |A_{m,\sigma}|\leq C_n\frac{\sigma^{2m+n-2}}{2^m(m!)^2}
 \qquad (m\geq1,\ 0<\sigma\leq\sigma_n).
\end{equation}

\medskip\noindent\textbf{Step 5.} We sum the higher-degree modes on a slightly larger annulus $\mathcal A'$ and convert the $L^2(\mathcal A')$ estimate into $C^j(\mathcal A)$ bounds via a spherical mean kernel.

Let $\mathcal A=\{r_-\leq |x|\leq r_+\}$, $0<r_-<r_+$, and $\mathcal A'=\{r_-/2<|x|<2r_+\}$. On $\mathcal A'$,
\[
 |\mathcal H_m(r)|\leq C_{\mathcal A'}D_{\mathcal A'}^m m!.
\]
Indeed, take $D_{\mathcal A'}\geq2+4n/r_-$ and put $M_m=\sup_{r_-/2\le r\le 2r_+}|\mathcal H_m(r)|/(D_{\mathcal A'}^m m!)$. The three-term recurrence gives
\[
 M_{m+1}\leq \frac{2(2m+n-2)}{r_-D_{\mathcal A'}(m+1)}M_m+\frac{M_{m-1}}{D_{\mathcal A'}^2m(m+1)}\qquad(m\geq1).
\]
The coefficients sum to at most $2n/(r_-D_{\mathcal A'})+1/(2D_{\mathcal A'}^2)\le1$, so $M_m\le\max\{M_0,M_1\}$ for all $m$.

Take $0<\sigma\leq\sigma_n$ with $\sigma<r_-/2$. By \eqref{eq:3.14}, $v_\sigma-v_{\mathrm{lim}}$ has exactly the scattered projections of degrees $m\geq1$. Applying Parseval on each sphere with $dS=|\Sn^{n-1}|\,d\bar S$ on the unit sphere and then using \eqref{eq:3.16}, we obtain
\[
 \begin{aligned}
 \norm{v_\sigma-v_{\mathrm{lim}}}_{L^2(\mathcal A')}^2
 &=|\Sn^{n-1}|\int_{r_-/2}^{2r_+}\sum_{m\geq1}h_m|A_{m,\sigma}\mathcal H_m(r)|^2 r^{n-1}\,dr\\
 &\leq C_{\mathcal A'}\sigma^{2n-4}
 \sum_{m\geq1}\frac{(m+1)^{n-2}}{(m!)^2}
 \left(\frac{D_{\mathcal A'}^2\sigma^4}{4}\right)^m
 \leq C'_{\mathcal A'}\sigma^{2n}.
 \end{aligned}
\]
The summands are nonnegative; after extracting $\sigma^4$ from the series, we bound the remaining factors $\sigma^{4(m-1)}$ by one, and the resulting series converges by the ratio test.

For the derivative bounds let $w=v_\sigma-v_{\mathrm{lim}}$. This function is smooth on $\mathcal A'$ by the exterior volume representation \eqref{eq:2.4} and solves $(\Delta+1)w=0$ in $\mathcal A'$. Choose $0<b<\min\{r_J,\dist(\mathcal A,\partial\mathcal A')\}$. For $x$ near $\mathcal A$, projecting $(\Delta+1)w=0$ onto constants on spheres centered at $x$ shows that the spherical mean solves \eqref{eq:3.4} with $m=0$ in the radius $s$ with value $w(x)$ at zero, so
\begin{equation}\label{eq:3.16a}
 \int_{\Sn^{n-1}}w(x+s\omega)\,d\bar S(\omega)=w(x)\mathcal J_0(s)\qquad(0<s<b).
\end{equation}
Since $\mathcal J_0>0$ on $(0,b)$, we normalize a nonnegative radial $\kappa_{\mathrm{loc}}\in C_c^\infty(B_b)$ by \eqref{eq:3.16b}; integrating the spherical mean \eqref{eq:3.16a} then yields \eqref{eq:3.16c} for $x$ near $\mathcal A$:
\begin{subequations}
\begin{align}
 \int_{B_b}\kappa_{\mathrm{loc}}(y)\mathcal J_0(|y|)\,dy&=1,\label{eq:3.16b}\\
 w(x)&=\int_{\mathcal A'}\kappa_{\mathrm{loc}}(x-y)w(y)\,dy.\label{eq:3.16c}
\end{align}
\end{subequations}
For every multi-index $\alpha$, differentiating under the integral gives
\[
 \sup_{\mathcal A}|\partial^\alpha w|\leq\norm{\partial^\alpha\kappa_{\mathrm{loc}}}_{L^2(\R^n)}\norm{w}_{L^2(\mathcal A')}=O_{\mathcal A,\alpha,n}(\sigma^n),
\]
which proves \eqref{eq:3.17} in every fixed $C^j$ norm.
\end{proof}

We next locate a zero at a fixed positive distance from both the origin and the incident axis. The modulus of $\mathcal H_0$ determines the radius, while the spherical mean of the incident wave bounds the axial coordinate.
\begin{lemma}\label{lem:limiting-zero}
For $n\geq2$, the field $v_{\mathrm{lim}}$ in \eqref{eq:3.17} has a transverse zero $x_*\in\interior\mathcal H$ with $|x_*|>0$.
\end{lemma}
\begin{proof}
It suffices to find $r_*>0$ and $z_*\in\R$ satisfying
\begin{equation}\label{eq:3.18}
 \mathcal H_0(r_*)=e^{iz_*},\qquad |z_*|<r_*,\qquad \left.\frac d{dr}|\mathcal H_0(r)|\right|_{r=r_*}\neq0.
\end{equation}
The transverse distance
$\rho_*=\sqrt{r_*^2-z_*^2}$
is then strictly positive. Take $x_*=\rho_*e_\perp+z_*d$ in dimension two and $x_*=(\rho_*,z_*)$ on the meridian section otherwise. Choose a local argument $\gamma_*$ of $\mathcal H_0$ and set
\[
 L_*(r)=\log|\mathcal H_0(r)|,\qquad \gamma_*(r_*)=z_*.
\]
The limiting field becomes
$v_{\mathrm{lim}}(r,z)=e^{iz}\bigl(1-\exp[L_*(r)+i(\gamma_*(r)-z)]\bigr)$.
At $(r_*,z_*)$,
\[
 D_{(r,z)}\begin{pmatrix}\operatorname{Re}(e^{-iz_*}v_{\mathrm{lim}})\\\operatorname{Im}(e^{-iz_*}v_{\mathrm{lim}})\end{pmatrix}
 =\begin{pmatrix}-L_*'(r_*)&0\\-\gamma_*'(r_*)&1\end{pmatrix}.
\]
Multiplication by $e^{-iz_*}$ is a rotation, and $\det D_{(\rho,z)}(r,z)=\rho/r$. Hence the section determinant in \eqref{eq:3.2} is $D_{v_{\mathrm{lim}}}(x_*)=-(\rho_*/r_*)L_*'(r_*)\ne0$.

To prove \eqref{eq:3.18}, write $J=\mathcal J_0$ and $Y=\mathcal Y_0$. At the first zero $r_J$ of $J$, the Wronskian and $J'(r_J)<0$ give $Y(r_J)>0$. Since $Y$ is negative near zero, its first positive zero $r_Y$ lies in $(0,r_J)$. On $(0,r_Y)$ we have $J>0$, $J'<0$ and $Y<0$. Thus
\[
 JY'=2c_\mu^2/(\pi r^{n-1})+J'Y>0,\qquad (J^2+Y^2)'=2(JJ'+YY')<0 .
\]
The squared modulus decreases strictly from infinity to $J(r_Y)^2<1$, so at the unique crossing $r_*\in(0,r_Y)$ where $|\mathcal H_0(r_*)|=1$ its derivative is strictly negative. Since $J(r_*)>0$ and $Y(r_*)<0$ on $(0,r_Y)$, we may choose $z_*=\arg\mathcal H_0(r_*)\in(-\pi/2,0)$. If $r_*\geq\pi/2$, then $|z_*|<r_*$ immediately; otherwise we use the spherical mean from Lemma~\ref{lem:monopole}:
\begin{equation}\label{eq:3.19}
 J(r)=\int_{\Sn^{n-1}}\cos(r\,\omega\cdot d)\,d\bar S(\omega)>\cos r
 \qquad(0<r\leq\pi).
\end{equation}
Indeed $|\omega\cdot d|<1$ almost everywhere since $n\geq2$, and cosine decreases strictly on $[0,\pi]$. By \eqref{eq:3.19}, $\cos|z_*|=J(r_*)>\cos r_*$, proving $|z_*|<r_*$ also in this case.
\end{proof}

\begin{proof}[Proof of Theorem~\ref{thm:3.1}]
Let $x_*$ be the zero from Lemma~\ref{lem:limiting-zero}. Identify complex fields on the section with $\R^2$-valued maps, and set $M=Dv_{\mathrm{lim}}(x_*)$. Use $\norm{\cdot}_{\mathrm{op}}$ for the Euclidean operator norm. Since $M$ is invertible, we can choose a small closed section disk $D_*$ of radius $\varrho_*$ about $x_*$, disjoint from the origin and the incident axis, and then $\delta_*>0$ so that
\begin{subequations}
\begin{align}
 \sup_{D_*}\norm{I-M^{-1}Dv}_{\mathrm{op}}&<1/2,\label{eq:3.20a}\\
 |M^{-1}v(x_*)|&<\varrho_*/4\label{eq:3.20b}
\end{align}
\end{subequations}
whenever $\norm{v-v_{\mathrm{lim}}}_{C^1(D_*)}<\delta_*$. Indeed, \eqref{eq:3.20a} holds with $1/4$ in place of $1/2$ for $v_{\mathrm{lim}}$ on a sufficiently small disk, and $v_{\mathrm{lim}}(x_*)=0$. The map $x'\mapsto x'-M^{-1}v(x')$ contracts $D_*$ into the disk of radius $3\varrho_*/4$ about $x_*$ by \eqref{eq:3.20a}--\eqref{eq:3.20b}. Its iterates converge by the geometric series estimate to a fixed point in $\interior D_*$. This zero of $v$ is transverse since \eqref{eq:3.20a} also makes $Dv$ invertible.

For $n\geq3$ we identify $D_*$ with its isometric image in a fixed meridian plane when restricting physical fields. Apply Lemma~\ref{lem:monopole} on a fixed compact annulus containing $D_*$ and avoiding the origin. Fix $\sigma>0$ so small that $D_*$ lies outside $\overline{B_{2\sigma}}$ and $\norm{v_\sigma-v_{\mathrm{lim}}}_{C^1(D_*)}<\delta_*/2$.

For $0<\eta_{\mathrm{sm}}<1/2$, choose a smooth cutoff $\chi_{\eta_{\mathrm{sm}}}$ satisfying
\[
\begin{gathered}
 0\leq\chi_{\eta_{\mathrm{sm}}}(s)\leq1,\qquad \chi_{\eta_{\mathrm{sm}}}(s)=1 \quad (0\leq s\leq1-\eta_{\mathrm{sm}}),\\
 \chi_{\eta_{\mathrm{sm}}}(s)>0 \quad (0\leq s<1),\qquad \chi_{\eta_{\mathrm{sm}}}(s)=0 \quad (s\geq1).
\end{gathered}
\]
For instance, take $\chi_{\eta_{\mathrm{sm}}}(s)=\int_{(s-1+\eta_{\mathrm{sm}})/\eta_{\mathrm{sm}}}^\infty \psi_0(v)\,dv$ with $\psi_0$ smooth, positive on $(0,1)$, zero elsewhere, and of integral one. Define the smooth radial approximation at wavenumber one
\[
 Q^{\mathrm{sm}}_{\sigma,\eta_{\mathrm{sm}}}(x)=1+\left(\frac{\alpha_\sigma^2}{\sigma^2}-1\right)\chi_{\eta_{\mathrm{sm}}}(|x|/\sigma).
\]
Since $\chi_{\eta_{\mathrm{sm}}}$ is identically $1$ near $0$, $Q^{\mathrm{sm}}_{\sigma,\eta_{\mathrm{sm}}}$ is constant in a neighborhood of the origin and hence smooth across $r=0$. For the fixed $\sigma$ and any finite $p\geq2$ with $p>n/2$,
\[
 \norm{Q^{\mathrm{sm}}_{\sigma,\eta_{\mathrm{sm}}}-Q_{\sigma,\alpha_\sigma}}_{L^p(\R^n)}
 \leq\left(\frac{\alpha_\sigma^2}{\sigma^2}-1\right)|B_\sigma\setminus B_{(1-\eta_{\mathrm{sm}})\sigma}|^{1/p} \longrightarrow0\qquad(\eta_{\mathrm{sm}}\downarrow0).
\]
Let $v_{\sigma,\eta_{\mathrm{sm}}}$ be the total field for $Q^{\mathrm{sm}}_{\sigma,\eta_{\mathrm{sm}}}$ at wavenumber one. Since $\sigma$ is now fixed (so the resolvent bound on $B_{2\sigma}$ may depend on $\sigma$), applying \eqref{eq:2.9} of Proposition~\ref{prop:stability} at wavenumber one with reference coefficient $Q_{\sigma,\alpha_\sigma}$, ball $B_{2\sigma}$ and exterior compact set $D_*$ gives $v_{\sigma,\eta_{\mathrm{sm}}}\to v_\sigma$ in $C^1(D_*)$ as $\eta_{\mathrm{sm}}\downarrow0$. Fix $\eta_{\mathrm{sm}}$ so small that $\norm{v_{\sigma,\eta_{\mathrm{sm}}}-v_\sigma}_{C^1(D_*)}<\delta_*/2$. The triangle inequality gives $\norm{v_{\sigma,\eta_{\mathrm{sm}}}-v_{\mathrm{lim}}}_{C^1(D_*)}<\delta_*$, so $v_{\sigma,\eta_{\mathrm{sm}}}$ has a transverse zero $x_{\sigma,\eta_{\mathrm{sm}}}\in\interior D_*$.

Returning to physical wavenumber $k$ via \eqref{eq:3.3}, set
\[
 q_*(x)=Q^{\mathrm{sm}}_{\sigma,\eta_{\mathrm{sm}}}(kx),\qquad u_*(x)=v_{\sigma,\eta_{\mathrm{sm}}}(kx),\qquad R_*=\frac\sigma k,\qquad a=\frac{x_{\sigma,\eta_{\mathrm{sm}}}}k.
\]
This rescaling multiplies $\Delta+1$ by $k^2$ and the radiation operator $\partial_r-i$ by $k$, so $u_*$ solves \eqref{eq:1.1} and satisfies the Sommerfeld radiation condition. Since $\alpha_\sigma>\sigma$ and $\chi_{\eta_{\mathrm{sm}}}$ is positive up to but not including $1$,
\[
 G(q_*)=B_{R_*},\qquad |a|>R_*,\qquad D_{u_*}(a)=k^2D_{v_{\sigma,\eta_{\mathrm{sm}}}}(x_{\sigma,\eta_{\mathrm{sm}}})\ne0.
\]
For $n\geq3$ the set $\Pi^{-1}(\{a\})$ is an $(n-2)$-sphere of zeros by axial symmetry and the positive transverse coordinate of $a$. If $u_*^{s,\infty}$ vanished identically, Rellich's lemma in Lemma~\ref{lem:well-posedness} would give
\[
 u_*(x)=e^{ikd\cdot x}\qquad(|x|>R_*).
\]
This contradicts $u_*(a)=0$.
\end{proof}

\subsection{The stream function and the multiplier identity}\label{sec:3.2}
For a real coefficient, the conserved current $J_u$ defines a real multiplier that modifies the total field locally while preserving the exterior scattered field. Because $S_u$ is constructed directly from $J_u$ on the simply connected disk $D$, it remains single-valued and smooth across field zeros without passing to a singular phase representation $\arg u$.

For a section set $E\subset\mathcal H$, write $E^\sharp=\Pi^{-1}(E)$. In dimension two, $E^\sharp=E$. For $n\geq3$, $E^\sharp$ is the solid of revolution of $E$ about $\R d$. The lift of a compact set is compact since $\Pi$ is continuous and $|\Pi x|=|x|$. We work on a disk $D\Subset\interior\mathcal H$, so for $n\geq3$ the lift $D^\sharp$ stays a positive distance from the axis.

For $n\geq3$ we use coefficients invariant under every orthogonal transformation $T$ fixing $d$. If $u$ is the physical total field of such a coefficient, then $u\circ T$ solves the same scattering problem: the incident wave and radiation condition are unchanged. Uniqueness in Lemma~\ref{lem:well-posedness} gives $u\circ T=u$, so we may work with the meridian profile. In the two section coordinates $x'$ (equal to $(\rho,z)$ for $n\geq3$), define
\begin{equation}\label{eq:4.1}
 W=\begin{cases}1,&n=2,\\\rho^{n-2},&n\geq3,\end{cases}\qquad \mathcal L=W^{-1}\Div(W\nabla).
\end{equation}
In dimension two, $\mathcal L=\Delta$. For $n\geq3$, the transverse space $d^\perp$ has dimension $n-1$. The radial part of its Laplacian gives, for any $C^2$ profile $f$,
\[
 \Delta(f\circ\Pi)=(\mathcal Lf)\circ\Pi,\qquad
 \mathcal L=\partial_{\rho\rho}+\partial_{zz}+(n-2)\rho^{-1}\partial_\rho
 \qquad(\rho>0).
\]

Let $u=u_R+iu_I\in C^2(D)$ solve
\[
 \mathcal Lu+k^2qu=0\qquad\text{in }D
\]
with $q$ real. Define the current
\begin{equation}\label{eq:4.2}
 J_u=\operatorname{Im}(\overline u\nabla u)=u_R\nabla u_I-u_I\nabla u_R.
\end{equation}
The product rule and the field equation give
\[
 \Div(WJ_u)=\operatorname{Im}\bigl(W|\nabla u|^2+\overline u\Div(W\nabla u)\bigr)
 =\operatorname{Im}\bigl(W|\nabla u|^2-k^2Wq|u|^2\bigr)=0.
\]
In this subsection $\mathcal R$ denotes the section rotation $\mathcal R(v_1,v_2)=(-v_2,v_1)$. For either $\vartheta\in\{-1,1\}$, the vector field $-\vartheta\mathcal R(WJ_u)$ has scalar curl $-\vartheta\Div(WJ_u)=0$. Since the disk $D$ is simply connected, integration from a fixed point in $D$ defines a real stream function $S_u$, unique up to a constant, with
\begin{equation}\label{eq:4.3}
 \nabla S_u=-\vartheta\mathcal R(WJ_u)=\vartheta W(J_{u,2},-J_{u,1}).
\end{equation}
Set $C_u=\vartheta WD_u$, where $D_u$ is the determinant in \eqref{eq:3.2}. Substituting \eqref{eq:4.2} into \eqref{eq:4.3} gives
\begin{subequations}
\begin{align}
 \nabla S_u\cdot\nabla u_R
 &=\vartheta W(J_{u,2}\partial_1u_R-J_{u,1}\partial_2u_R)
  =\vartheta Wu_R D_u,\label{eq:4.4a}\\
 \nabla S_u\cdot\nabla u_I
 &=\vartheta W(J_{u,2}\partial_1u_I-J_{u,1}\partial_2u_I)
  =\vartheta Wu_I D_u.\label{eq:4.4b}
\end{align}
\end{subequations}
Combining \eqref{eq:4.4a} and \eqref{eq:4.4b}, we obtain
\begin{equation}\label{eq:4.5}
 \nabla S_u\cdot\nabla u=C_u u.
\end{equation}

At a transverse zero $a\in D$ we choose $\vartheta=\sgn D_u(a)$. Since $u_R(a)=u_I(a)=0$, we have $J_u(a)=0$. With $(DJ_u)_{ij}=\partial_j J_{u,i}$, differentiation of \eqref{eq:4.2} gives
\[
 DJ_u(a)=\begin{pmatrix}0&-D_u(a)\\D_u(a)&0\end{pmatrix}=D_u(a)\mathcal R.
\]
Because $J_u(a)=0$, the term arising from differentiating $W$ in \eqref{eq:4.3} vanishes at $a$. Since $\mathcal R^2=-I$, we find
\begin{equation}\label{eq:4.6}
 \nabla S_u(a)=0,\qquad
 D^2S_u(a)=-\vartheta W(a)\mathcal RDJ_u(a)
 =-\vartheta W(a)D_u(a)\mathcal R^2=W(a)|D_u(a)|I.
\end{equation}
Thus $S_u$ has a nondegenerate local minimum in the section. In Section~\ref{sec:4} we use this minimum to choose the scale of the level sets.

The multiplier identity itself uses only \eqref{eq:4.5}. Let $F$ be a positive smooth real function and put $h=F(S_u)$. The weighted product and chain rules give
\begin{align*}
 \mathcal L(hu)&=h\mathcal Lu+u\mathcal Lh+2\nabla h\cdot\nabla u,\\
 \mathcal Lh&=F''(S_u)|\nabla S_u|^2+F'(S_u)\mathcal LS_u,\\
 \nabla h\cdot\nabla u&=F'(S_u)C_u u.
\end{align*}
Since $\mathcal Lu=-k^2qu$, it follows that
\[
 \mathcal L(hu)+k^2qhu=u\bigl[F''(S_u)|\nabla S_u|^2+F'(S_u)(\mathcal LS_u+2C_u)\bigr].
\]
We cancel the right-hand side by setting
\begin{equation}\label{eq:4.7}
 \tilde u=F(S_u)u,\qquad \tilde q=q-\frac{F''(S_u)|\nabla S_u|^2+F'(S_u)(\mathcal LS_u+2C_u)}{k^2F(S_u)}.
\end{equation}
Then $\tilde q$ is real and
\[
 \mathcal L\tilde u+k^2\tilde q\tilde u=0\qquad\text{in }D.
\]
Suppose now that $q,u$ come from a smooth global coefficient and its physical total field. Iterating \eqref{eq:2.13} in \eqref{eq:2.4} gives smoothness of $u$, and \eqref{eq:4.3} then gives smoothness of $S_u$. Let $V$ be an inner collar of $\partial D$. If $F$ is identically one on a neighborhood of $S_u(V)$, then \eqref{eq:4.7} yields
\[
 \tilde u=u,\qquad \tilde q=q \qquad\text{in }V.
\]
Lifting \eqref{eq:4.7} to $D^\sharp$ and keeping $(u,q)$ outside $D^\sharp$ yields smooth global extensions: by \eqref{eq:4.7}, $(\tilde u,\tilde q)$ coincides with $(u,q)$ on $V^\sharp$ near $\partial D^\sharp$, and for $n\geq3$ the lift is supported strictly away from the axis $\rho=0$.
\begin{remark}
The denominator in \eqref{eq:4.7} is $k^2F(S_u)>0$. Equation \eqref{eq:4.5} supplies the factor $u$ without division by the total field, so the transformation remains regular even at a transverse zero.
\end{remark}

\subsection{Control of the sign of the coefficient}\label{sec:3.3}
We choose $F$ so that the coefficient increases just inside the outer level. Any decrease must be confined to a core where the original contrast is bounded below by a positive constant. Define
\begin{equation}\label{eq:4.8}
 \psi(v)=\begin{cases}e^{-1/v},&v>0,\\0,&v\leq0.\end{cases}
\end{equation}
On $v>0$, each derivative is $e^{-1/v}$ times a polynomial in $1/v$. Thus $\psi$ is smooth and flat at zero.

\begin{proposition}\label{prop:4.2}
Let $q_b\geq1$ be smooth with compactly supported contrast, invariant under every orthogonal transformation fixing $d$ if $n\geq3$. Let $u_b$ be its physical total field. On a disk $D\Subset\interior\mathcal H$, fix the sign and additive constant in \eqref{eq:4.3} and write $S=S_{u_b}$. Take all level sets of $S$ within $D$. Assume that $0<\tau\leq1/4$ and
\begin{equation}\label{eq:4.9}
 \{S\leq\tau\}\Subset D,\qquad \varnothing\neq\{S\leq\tau/2\}^\sharp\Subset G(q_b).
\end{equation}
Suppose further that
\begin{equation}\label{eq:4.10}
 \frac{|\nabla S|^2}{2\tau^2}>|\mathcal LS+2C_{u_b}|\qquad\text{on }\{\tau/2\leq S\leq\tau\}.
\end{equation}
For $0.99\leq c\leq1$, define $U_c=\{x'\in D:S(x')<c\tau\}$. There exists $\eta_0>0$, independent of $c$, such that for $0<\eta\leq\eta_0$ the transformation \eqref{eq:4.7} with
\begin{equation}\label{eq:4.11}
 F_{c,\eta}(s)=1-\eta\psi(c\tau-s)
\end{equation}
produces a smooth coefficient $\widehat q_{c,\eta}\geq1$ satisfying
\begin{equation}\label{eq:4.12}
 G(\widehat q_{c,\eta})=G(q_b)\cup U_c^\sharp.
\end{equation}
Its physical total field $\widehat u_{c,\eta}$ agrees with $u_b$ outside $D^\sharp$. For every integer $m\geq0$, with norms on $\R^n$,
\begin{equation}\label{eq:4.13}
 \sup_{0.99\leq c\leq1}\bigl(\norm{\widehat q_{c,\eta}-q_b}_{C^m}+\norm{\widehat u_{c,\eta}-u_b}_{C^m}\bigr)\leq C_m\eta.
\end{equation}
The maps $(c,\eta)\mapsto\widehat q_{c,\eta}-q_b$ and $(c,\eta)\mapsto\widehat u_{c,\eta}-u_b$ are smooth on $[0.99,1]\times[0,\eta_0]$ in every $C^m(\R^n)$ norm and vanish at $\eta=0$.
\end{proposition}
\begin{proof}
We begin by writing down the difference formulas on $D$ and verify the proposition in three steps: first, we prove strict positivity of the contrast increment on the outer collar (Step~1); second, we control the perturbation in the core to choose $\eta_0$, establish \eqref{eq:4.12}, and identify $\widehat u_{c,\eta}$ with the physical total field (Step~2); and third, we prove the uniform $C^m$ bound \eqref{eq:4.13} and smooth parameter dependence (Step~3).

Write $\chi_c(s)=\psi(c\tau-s)$. Since $0\leq\chi_c\leq1$, for $0\leq\eta\leq1/2$ we have
\[
 F_{c,\eta}=1-\eta\chi_c\geq\frac12.
\]
By \eqref{eq:4.7}, the field difference in the section is $\widehat u_{c,\eta}-u_b=-\eta\chi_c(S)u_b$, and the coefficient difference is
\begin{equation}\label{eq:4.14}
 \widehat q_{c,\eta}-q_b=\frac{\eta}{k^2F_{c,\eta}(S)}\bigl[\chi_c''(S)|\nabla S|^2+\chi_c'(S)(\mathcal LS+2C_{u_b})\bigr].
\end{equation}
For $S\geq c\tau$, $\chi_c(S)$ and all derivatives of $\chi_c$ at $S$ vanish, so both differences are smooth across $S=c\tau$ by flatness. Set $K=\{S\leq\tau\}$, a compact subset of $D$ by \eqref{eq:4.9}. Since $c\leq1$, the lifted differences are supported in $K^\sharp\Subset D^\sharp$ and extend smoothly by zero outside $D^\sharp$.

\medskip\noindent\textbf{Step 1.} We verify that $\widehat q_{c,\eta}>q_b$ on the outer layer $\{\tau/2\leq S<c\tau\}^\sharp$.

For $s<c\tau$, set $v=c\tau-s$. Differentiating with respect to $s$ gives
\[
 \chi_c'(s)=-e^{-1/v}v^{-2},\qquad
 \chi_c''(s)=e^{-1/v}(v^{-4}-2v^{-3}).
\]
If $\tau/2\leq s<c\tau$, then $0<v\leq\tau/2\leq1/8$. In particular, $1-2v\geq1/2$ and
\begin{equation}\label{eq:4.15}
 \frac{\chi_c''(s)}{|\chi_c'(s)|}=\frac{1-2v}{v^2}\geq\frac1{2\tau^2}.
\end{equation}
On $\{\tau/2\leq S<c\tau\}$, equations \eqref{eq:4.10} and \eqref{eq:4.15} yield
\begin{align*}
 &\chi_c''(S)|\nabla S|^2+\chi_c'(S)(\mathcal LS+2C_{u_b})\\
 &\quad=|\chi_c'(S)|\left(\frac{\chi_c''(S)}{|\chi_c'(S)|}|\nabla S|^2-(\mathcal LS+2C_{u_b})\right)\\
 &\quad\geq|\chi_c'(S)|\left(\frac{|\nabla S|^2}{2\tau^2}-|\mathcal LS+2C_{u_b}|\right)>0.
\end{align*}
For $0<\eta\leq1/2$, \eqref{eq:4.14} therefore gives $\widehat q_{c,\eta}>q_b$ on $\{\tau/2\leq S<c\tau\}^\sharp$.

\medskip\noindent\textbf{Step 2.} We control $\widehat q_{c,\eta}-q_b$ in the core $\{S\leq\tau/2\}^\sharp$ to determine $\eta_0$, deduce \eqref{eq:4.12}, and identify $\widehat u_{c,\eta}$ as the physical total field.

By \eqref{eq:4.9},
\[
 K_{\mathrm{core}}=\{S\leq\tau/2\}^\sharp,\qquad
 m_b=\min_{K_{\mathrm{core}}}(q_b-1)>0.
\]
The bracket in \eqref{eq:4.14} is bounded uniformly on $[0.99,1]\times\{S\leq\tau/2\}$ by compactness. Since $F_{c,\eta}\geq1/2$, there is a constant $C_b>0$, independent of $c$ and $\eta$, such that $|\widehat q_{c,\eta}-q_b|\leq C_b\eta$ on $K_{\mathrm{core}}$. Choose
\[
 \eta_0=\min\left\{\frac12,\frac{m_b}{2C_b}\right\}.
\]
Then $\widehat q_{c,\eta}\geq1+m_b/2$ on $K_{\mathrm{core}}$ for $0\leq\eta\leq\eta_0$. Combining the three regimes $\{S\leq\tau/2\}$, $\{\tau/2<S<c\tau\}$, and $\{S\geq c\tau\}$ in $D$ gives, for $0<\eta\leq\eta_0$,
\[
 \widehat q_{c,\eta}\begin{cases}>1,&S\leq\tau/2,\\>q_b,&\tau/2<S<c\tau,\\=q_b,&S\geq c\tau.\end{cases}
\]
Since $c>1/2$ and $\widehat q_{c,\eta}=q_b$ outside $D^\sharp$, this proves \eqref{eq:4.12}; at $\eta=0$ the transformation is the identity. Moreover, the lifted field solves \eqref{eq:1.1} with coefficient $\widehat q_{c,\eta}$ by \eqref{eq:4.7} and agreement near $\partial(D^\sharp)$. Outside $D^\sharp$ the scattered field for the same incident wave is unchanged and hence satisfies the radiation condition, so uniqueness in Lemma~\ref{lem:well-posedness} identifies the extension with the physical total field.

\medskip\noindent\textbf{Step 3.} We prove the uniform $C^m$ bound \eqref{eq:4.13} and smooth parameter dependence on $[0.99,1]\times[0,\eta_0]$.

Choose $\zeta\in C_c^\infty(D)$ equal to one near $K$, and on $D$ put
\begin{align*}
 A_{c,\eta}&=\frac{\zeta}{k^2F_{c,\eta}(S)}
 \bigl[\chi_c''(S)|\nabla S|^2+\chi_c'(S)(\mathcal LS+2C_{u_b})\bigr],\\
 B_c&=-\zeta\chi_c(S)u_b.
\end{align*}
Use the same notation for the lifts extended by zero. On the parameter rectangle the cutoff does not change the differences:
\begin{equation}\label{eq:4.16}
 \widehat q_{c,\eta}-q_b=\eta A_{c,\eta},\qquad
 \widehat u_{c,\eta}-u_b=\eta B_c.
\end{equation}
Formulas \eqref{eq:4.16} extend the two maps to an open neighborhood of the rectangle, since $F_{c,\eta}\geq1-|\eta|$ and $\eta_0\leq1/2$. The extensions are jointly smooth in $(c,\eta,x)$ with spatial support in $(\supp\zeta)^\sharp$, so every mixed derivative of $A_{c,\eta}$ and $B_c$ is uniformly bounded on the rectangle times $\R^n$. The explicit factor $\eta$ yields \eqref{eq:4.13}. On compact parameter neighborhoods, uniform continuity of the mixed derivatives on the fixed spatial support gives convergence of parameter difference quotients in each $C^m(\R^n)$ norm, and iterating proves smooth dependence.
\end{proof}

\section{Fitting the support to the level sets}\label{sec:4}
By Proposition~\ref{prop:4.2}, the modified positive contrast region is the union of the reference region and a lifted stream-function sublevel set. Because a union of smooth convex domains need not be convex, we fit the boundary of a convex reference body to the sublevel sets in the section. The resulting support function determines only the convex hull of the union; to recover the union itself, we combine uniqueness of supporting points with a common interior point in the section.

\subsection{Scaled coordinates}\label{sec:4.1}
Take $q_*,u_*,a,R_*$ from Theorem~\ref{thm:3.1}. Define
\[
 r_0=|a|,\qquad e=\frac a{r_0},\qquad \vartheta=\sgn D_{u_*}(a).
\]
Since $r_0>R_*$ and $|\Pi x|=|x|$, we can choose a disk $D_0$ centered at $a$ with
\[
 \overline D_0\subset\interior\mathcal H,\qquad
 (\overline D_0)^\sharp\cap\overline B_{R_*}=\varnothing.
\]
By continuity of $D_{u_*}$, we may shrink $D_0$ so that
\begin{equation}\label{eq:5.1}
 \min_{\overline D_0}\vartheta D_{u_*}>0.
\end{equation}
For each physical total field $u$ on $D_0$ we retain the same sign $\vartheta$ in \eqref{eq:4.3} and normalize $S_u$ by $S_u(a)=0$; nearby perturbed fields need not vanish at $a$, as $u(a)=0$ is required only for the initial radial field $u_*$. Set
\[
 \alpha_*=W(a)|D_{u_*}(a)|>0,\qquad \mathbb D_R=\{\xi\in\R^2:|\xi|<R\}\quad(R>0),
\]
where $\mathbb D_R$ denotes the open disk of radius $R$ in the scaled coordinates. Introduce a geometric scale $\ell>0$ and define
\begin{equation}\label{eq:5.2}
 x'=a+\ell\xi,\qquad \tau=\alpha_*\ell^2,\qquad P[u](\xi)=\frac{S_u(a+\ell\xi)}\tau.
\end{equation}
We choose $\ell$ sufficiently small that
\[
 a+\ell\overline{\mathbb D}_3\subset D_0,\qquad \tau\leq\frac14.
\]
Write
\[
 P_*=P[u_*],\qquad P_{\mathrm{rad}}(\xi)=\frac{|\xi|^2}{2}.
\]
The normalization and \eqref{eq:4.6} give $P_*(0)=0$, $\nabla P_*(0)=0$ and
\[
 D^2P_*(\xi)=\frac{D^2S_{u_*}(a+\ell\xi)}{\alpha_*}\longrightarrow I
 \qquad\text{uniformly on }\overline{\mathbb D}_3.
\]
Integrating along the segments from $0$ to $\xi$ gives convergence of the gradients and the values as well. Thus
\[
 P_*\longrightarrow P_{\mathrm{rad}}\qquad\text{in }C^2(\overline{\mathbb D}_3)\quad(\ell\downarrow0).
\]
For a real $C^2$ function on $\overline{\mathbb D}_3$, define
\[
 \norm P_{(2)}=\max\left\{\sup|P|,\sup|\nabla P|,\sup\norm{D^2P}_{\mathrm{op}}\right\}.
\]
Require $\ell$ to be small enough that
\[
 \norm{P_*-P_{\mathrm{rad}}}_{(2)}<0.004.
\]
The admissible set is the closed ball
\begin{equation}\label{eq:5.3}
 \mathcal X=\{P\in C^2(\overline{\mathbb D}_3;\R):\norm{P-P_*}_{(2)}\leq0.004\}.
\end{equation}
The triangle inequality gives $\norm{P-P_{\mathrm{rad}}}_{(2)}<0.008$ for every $P\in\mathcal X$. In particular, on $\overline{\mathbb D}_3$,
\begin{equation}\label{eq:5.4}
 \bigl|P(\xi)-|\xi|^2/2\bigr|<0.01,\qquad |\nabla P(\xi)-\xi|<0.01,\qquad \norm{D^2P(\xi)-I}_{\mathrm{op}}<0.01.
\end{equation}
All level sets of $P$ are taken in $\overline{\mathbb D}_3$. We have
\[
 \begin{aligned}
 P\leq1/2&\ \Longrightarrow\ |\xi|^2<1.02<1.02^2, &
 P\leq1&\ \Longrightarrow\ |\xi|^2<2.02<1.43^2,\\
 |\xi|\leq1.4&\ \Longrightarrow\ P<0.98+0.01=0.99, &
 P\geq1/2&\ \Longrightarrow\ |\xi|^2>0.98.
 \end{aligned}
\]
When $P\geq1/2$, we have $|\nabla P|>\sqrt{0.98}-0.01>0.96$. Thus
\begin{equation}\label{eq:5.5}
\begin{gathered}
 \{P\leq1/2\}\subset \mathbb D_{1.02},\qquad \mathbb D_{1.4}\subset\{P<0.99\},\qquad \{P\leq1\}\subset \mathbb D_{1.43},\\
 |\nabla P|>0.96\quad\text{on }\{1/2\leq P\leq1\}.
\end{gathered}
\end{equation}
For the multiplier estimate on the collar, suppose that $P=P[u]\in\mathcal X$ for a physical total field $u$ satisfying
\[
 \norm u_{C^1(D_0)}\leq M_*,\qquad M_*=\norm{u_*}_{C^1(D_0)}+1.
\]
At $x'=a+\ell\xi$ in $D=a+\ell\mathbb D_3$, equation \eqref{eq:5.2} gives
\[
 \nabla_{x'}S_u=\alpha_*\ell\nabla_\xi P,\qquad D^2_{x'}S_u=\alpha_*D^2_\xi P.
\]
On $1/2\leq P\leq1$, we have $|\nabla_\xi P|^2/2>0.96^2/2>0.46$, so
\begin{equation}\label{eq:5.6}
 \frac{|\nabla S_u|^2}{2\tau^2}=\frac{|\nabla_\xi P|^2}{2\ell^2}>\frac{0.46}{\ell^2}.
\end{equation}
On the other hand,
\[
 \mathcal LS_u=\alpha_*\bigl(\Delta_\xi P+\ell\nabla_{x'}\log W(a+\ell\xi)\cdot\nabla_\xi P\bigr).
\]
For $n\geq3$, $\nabla\log W=((n-2)/\rho,0)$ is bounded on $D_0$ since $\overline D_0$ misses the axis. For $n=2$, $\nabla\log W=0$. By \eqref{eq:5.4}, $|\Delta_\xi P|\leq2.02$ and $|\nabla_\xi P|\leq3.01$. Also, \eqref{eq:3.2} gives $|D_u|\leq2M_*^2$. Thus for $\ell\leq1$ we obtain
\begin{equation}\label{eq:5.7}
 |\mathcal LS_u+2C_u|\leq C_{\mathrm{col}},
\end{equation}
where, taking the suprema over $D_0$, we set
\[
 C_{\mathrm{col}}=\alpha_*\bigl(2.02+3.01\norm{\nabla\log W}_\infty\bigr)
                   +4M_*^2\norm W_\infty.
\]
This constant is independent of $\ell$ and $u$. We require
\[
 \frac{0.46}{\ell^2}>C_{\mathrm{col}}.
\]
Equations \eqref{eq:5.6} and \eqref{eq:5.7} then imply \eqref{eq:4.10} on $\{x'\in D:\tau/2\leq S_u(x')\leq\tau\}$.

For any $P\in\mathcal X$ and $0.99\leq c\leq1$, define the closed sublevel set, its interior, and its lift by
\[
 \begin{gathered}
 E_c(P)=\{a+\ell\xi:\xi\in\overline{\mathbb D}_3,\ P(\xi)\leq c\},\\
 U_c(P)=\interior E_c(P),\qquad L_c(P)=E_c(P)^\sharp.
 \end{gathered}
\]
The inequality $D^2P\geq0.99I$ on $\overline{\mathbb D}_3$ makes $E_c(P)$ strictly convex. By \eqref{eq:5.5}, $a$ is an interior point, and the level $P=c$ lies inside $\mathbb D_3$ with nonvanishing gradient. Hence $\partial E_c(P)=\{a+\ell\xi:\xi\in\mathbb D_3,\ P(\xi)=c\}$ is a closed $C^2$ hypersurface, and $E_c(P)=\overline{U_c(P)}$. For $n\geq3$ the lift is a product with $\Sn^{n-2}$ in the coordinates $(\rho,z,\omega)$, since $\rho>0$ throughout the sublevel set. Thus in every dimension
\begin{equation}\label{eq:5.9}
 U_c(P)=\{a+\ell\xi:\xi\in\mathbb D_3,\ P(\xi)<c\},\qquad \overline{U_c(P)^\sharp}=L_c(P).
\end{equation}

\subsection{Support functions of the sublevel sets}\label{sec:4.2}
We will reconstruct a convex body from its support function. For a nonempty compact set $K\subset\R^m$, the support function is
\[
 h_K(N)=\max_{x\in K}x\cdot N,\qquad N\in\Sn^{m-1}.
\]
Let $\nabla_S$ and $\nabla_S^2$ denote the gradient and covariant Hessian for the round metric on $\Sn^{n-1}$. We identify the Hessian with a self-adjoint map on each tangent space. For $h\in C^2(\Sn^{n-1})$, set
\[
\begin{gathered}
 K(h)=\{x\in\R^n:x\cdot N\leq h(N)\text{ for all }N\in\Sn^{n-1}\},\\
 Q_h=\nabla_S^2h+hI,\qquad X_h(N)=h(N)N+\nabla_Sh(N).
\end{gathered}
\]
For background on support functions and curvature see \cite[\S\S1.7 and 2.5]{S14}. We first recall the curvature criterion characterizing support functions of smooth strictly convex bodies.

\begin{lemma}\label{lem:support-criterion}
Let $h\in C^2(\Sn^{n-1})$ satisfy $h>0$ and $Q_h>0$ everywhere on $\Sn^{n-1}$. Then $K(h)$ is a strictly convex body satisfying $\overline B_{\min h}\subset K(h)\subset\overline B_{\max h}$ and $h_{K(h)}=h$. Moreover, $X_h$ is a $C^1$ diffeomorphism (and a $C^\infty$ diffeomorphism if $h\in C^\infty(\Sn^{n-1})$) from $\Sn^{n-1}$ onto $\partial K(h)$, the outer unit normal at $X_h(N)$ is $N$, the differential of the Gauss map is $Q_h^{-1}$, and under our sign convention the principal radii of curvature of $\partial K(h)$ are the eigenvalues of $Q_h$.
\end{lemma}
\begin{proof}
The intersection $K(h)$ is closed and convex, and the defining inequalities immediately give $\overline B_{\min h}\subset K(h)\subset\overline B_{\max h}$. Fix $N\in\Sn^{n-1}$. Along a unit-speed great circle $\omega(\theta)$ starting at $N$ ($\omega(0)=N$), set
\[
 f(\theta)=h(\omega(\theta))-X_h(N)\cdot\omega(\theta).
\]
The definition of $X_h$ gives $f(0)=f'(0)=0$. Since $\omega''=-\omega$ and $\omega$ is a geodesic,
\[
 f''(\theta)+f(\theta)=Q_h(\omega(\theta))[\omega'(\theta),\omega'(\theta)].
\]
Solving this initial value problem gives
\[
 f(\theta)=\int_0^\theta\sin(\theta-\varphi)\,Q_h(\omega(\varphi))[\omega'(\varphi),\omega'(\varphi)]\,d\varphi>0
 \qquad(0<\theta\leq\pi),
\]
since $\sin(\theta-\varphi)>0$ for $0<\varphi<\theta\leq\pi$. Every direction other than $N$ occurs on such an arc, including $-N$. Thus $X_h(N)\in K(h)$, with equality only in direction $N$, and $h_{K(h)}=h$.

Conversely, if $x\in\partial K(h)$, the minimum of $h(N')-x\cdot N'$ over $N'\in\Sn^{n-1}$ must be zero, since a strictly positive minimum would allow an open ball around $x$ to lie inside $K(h)$. At any minimizing direction $N$, the value and the tangential derivative give
\[
 x\cdot N=h(N),\qquad x-(x\cdot N)N=\nabla_Sh(N),
\]
whence $x=X_h(N)$. Each supporting hyperplane meets $K(h)$ at a single point, so $K(h)$ is strictly convex and $X_h$ is a bijection onto $\partial K(h)$. For $v\perp N$, the normal components cancel in the Euclidean differential:
\[
 dX_h(N)[v]=(\nabla_Sh\cdot v)N+hv+\nabla_S^2h\,v-(\nabla_Sh\cdot v)N=Q_hv.
\]
Since $Q_h$ is invertible, $X_h$ is an injective immersion of $\Sn^{n-1}$ and hence an embedding; when $h$ is smooth, $\partial K(h)$ is therefore smooth. Moreover, the outer unit normal at $X_h(N)$ is $N$, so the differential of the Gauss map is $Q_h^{-1}$, and under our sign convention the principal radii of curvature are the eigenvalues of $Q_h$.
\end{proof}

For these sublevel sets, define the section unit normal
\[
 \nu(\theta)=\begin{cases}(\cos\theta,\sin\theta),&n=2,\\(\sin\theta,\cos\theta),&n\geq3,\end{cases}
\]
with $\theta$ taken modulo $2\pi$ in dimension two and $\theta\in[0,\pi]$ denoting the polar angle from the incident axis for $n\geq3$. Write $T(\theta)=\nu'(\theta)$. For $P\in\mathcal X$ and $0.99\leq c\leq1$, define
\[
 H_P(c,\theta)=h_{E_c(P)}(\nu(\theta)).
\]

\begin{proposition}\label{prop:level-support}
Let $P\in\mathcal X$ and $0.99\leq c\leq1$.
\begin{enumerate}[label=\textup{(\roman*)}]
\item For every $N\in\Sn^{n-1}$, choosing $\theta$ with $\nu(\theta)=\Pi N$ gives $h_{L_c(P)}(N)=H_P(c,\theta)$. Moreover, $E_c(P)$ has a unique contact point $a+\ell\xi$ with outer normal $\nu(\theta)$, and writing $\xi=\xi_P(c,\theta)$ and $\gamma=\gamma_P(c,\theta)=|\nabla P(\xi)|$ yields
\begin{equation}\label{eq:5.13}
 P(\xi)=c,\qquad \nabla P(\xi)=\gamma\nu(\theta),\qquad H_P(c,\theta)=(a+\ell\xi)\cdot\nu(\theta),
\end{equation}
together with the uniform bounds
\begin{equation}\label{eq:5.14}
 1.4<|\xi|<1.43,\qquad 1.39<\gamma<1.44,\qquad 0.99I<D^2P(\xi)<1.01I.
\end{equation}
\item The maps $(\xi,\gamma)$ are $C^1$ in $(c,\theta)$ (and smooth if $P$ is smooth), and $H_P$ is jointly $C^2$ (smooth if $P$ is smooth) with
\begin{equation}\label{eq:5.16}
 \partial_cH_P=\frac\ell\gamma>0,\qquad \partial_\theta H_P=(a+\ell\xi)\cdot T,
\end{equation}
\begin{equation}\label{eq:5.18}
 \frac{1.39}{1.01}\ell<H_P+\partial_{\theta\theta}H_P<\frac{1.44}{0.99}\ell,
\end{equation}
and
\begin{equation}\label{eq:5.19}
 \begin{gathered}
 \partial_{cc}H_P=-\ell\frac{\gamma_c}{\gamma^2},\qquad \partial_{\theta c}H_P=-\ell\frac{\gamma_\theta}{\gamma^2},\\
 |\partial_cH_P|+|\partial_{cc}H_P|+2|\partial_{\theta c}H_P|\leq C\ell,
 \end{gathered}
\end{equation}
where $C$ is independent of $P$, $c$, $\theta$, and all sufficiently small $\ell$.
\item For each $v\in\Sn^1$, we have $\partial_r P(rv)\geq1.39$ on $[1.4,1.43]$, and for any $P,\tilde P\in\mathcal X$,
\begin{equation}\label{eq:5.20}
 \sup_{c,\theta}|H_P(c,\theta)-H_{\tilde P}(c,\theta)|\leq\frac\ell{1.39}\norm{P-\tilde P}_\infty.
\end{equation}
\end{enumerate}
\end{proposition}
\begin{proof}
\textup{(i)} For $n=2$ the lift is the identity. For $n\geq3$, write $x=\rho\omega+zd$ and $N=\sin\theta\,\omega_N+\cos\theta\,d$; then
\[
 x\cdot N=\rho\sin\theta\,\omega\cdot\omega_N+z\cos\theta
 \leq\rho\sin\theta+z\cos\theta.
\]
Since $\rho>0$, the unique maximizing azimuth is $\omega_N$ for $0<\theta<\pi$, while at the poles all azimuths give the same value, so $h_{L_c(P)}(N)=H_P(c,\theta)$ on the whole sphere. Strict convexity gives a unique contact point $a+\ell\xi$ of $E_c(P)$ with outer normal $\nu(\theta)$, and since $\nabla P$ points out of the sublevel set, \eqref{eq:5.13} holds. The bound $P<0.99$ on $\overline{\mathbb D}_{1.4}$ together with \eqref{eq:5.4}--\eqref{eq:5.5} yields \eqref{eq:5.14}.

\textup{(ii)} The Jacobian of $(\nabla P(\xi)-\gamma\nu,P(\xi)-c)=0$ with respect to $(\xi,\gamma)$ is
\[
 M=\begin{pmatrix}D^2P(\xi)&-\nu\\\gamma\nu^T&0\end{pmatrix}.
\]
If $M(v,s)^T=0$, then $D^2P(\xi)v=s\nu$ and $\nu\cdot v=0$, so $v^TD^2P(\xi)v=0$, forcing $v=0$ and $s=0$. The same argument applies to all symmetric Hessians and scalars $\gamma$ satisfying the non-strict bounds in \eqref{eq:5.14} with $|\nu|=1$; since this enlarged family of matrices $M$ is compact, $M^{-1}$ is uniformly bounded.

For each $P\in\mathcal X$, the implicit function theorem gives $C^1$ dependence of $(\xi,\gamma)$ on $(c,\theta)$ (and smoothness if $P$ is smooth). Since $|\xi|<1.43<3$, the system $(\nabla P(\xi)-\gamma\nu,P(\xi)-c)=0$ extends locally past $c=0.99$ and $c=1$, and for $n\geq3$ we can continue $\nu(\theta)$ past $0$ and $\pi$; the local solutions agree on overlaps by uniqueness of the section contact with $\gamma>0$. Differentiating \eqref{eq:5.13} gives
\begin{equation}\label{eq:5.15}
 M\begin{pmatrix}\xi_c&\xi_\theta\\\gamma_c&\gamma_\theta\end{pmatrix}=\begin{pmatrix}0&\gamma T\\1&0\end{pmatrix}.
\end{equation}
In particular, $\nu\cdot\xi_c=1/\gamma$ and $\nu\cdot\xi_\theta=0$, which yields \eqref{eq:5.16}. Both right-hand sides in \eqref{eq:5.16} are $C^1$, so $H_P$ is jointly $C^2$ (smooth if $P$ is smooth). Since $\xi_\theta\perp\nu$, we have $\xi_\theta=(\xi_\theta\cdot T)T$, and the second column of \eqref{eq:5.15} gives $T^TD^2P(\xi)\xi_\theta=\gamma$, whence $\xi_\theta=\gamma(T^TD^2P(\xi)T)^{-1}T$. Differentiating the second identity in \eqref{eq:5.16} and using $T'=-\nu$, we obtain
\[
 H_P+\partial_{\theta\theta}H_P=\ell\frac\gamma{T^TD^2P(\xi)T},
\]
and \eqref{eq:5.14} yields \eqref{eq:5.18}. Differentiating the first identity in \eqref{eq:5.16} together with the uniform bound for $M^{-1}$ in \eqref{eq:5.15} gives \eqref{eq:5.19}.

\textup{(iii)} Fix $v\in\Sn^1$. We have $P(1.4v)<0.99$ and $P(1.43v)>1$, while for $r\in[1.4,1.43]$,
\[
 \partial_rP(rv)=\nabla P(rv)\cdot v\geq r-0.01\geq1.39.
\]
Let $r_P(c,v)\in[1.4,1.43]$ be the unique solution of $P(r_P(c,v)v)=c$. For $P,\tilde P\in\mathcal X$, the mean value theorem gives
\[
 |r_P(c,v)-r_{\tilde P}(c,v)|\leq\frac1{1.39}\norm{P-\tilde P}_\infty.
\]
Each sublevel set $E_c(P)$ contains $a$ and is convex; on each ray from $a$, matching points of the longer segment to themselves up to the shorter endpoint and to that endpoint thereafter yields
\[
 d_H(E_c(P),E_c(\tilde P))\leq\ell\sup_v|r_P(c,v)-r_{\tilde P}(c,v)|.
\]
For nonempty compact sets $K,L$, $|h_K(N)-h_L(N)|\leq d_H(K,L)$ for each unit $N$ (as verified in the proof of Proposition~\ref{prop:5.1}\textup{(ii)} below), which implies \eqref{eq:5.20}.
\end{proof}

\subsection{Positive curvature and an exposed outer patch}\label{sec:4.3}
We now fit a convex body to the outer sublevel set $L_1(P)$ while keeping the initial radial support $\overline B_{R_*}$ and the compact core in its interior. In dimension two, $Q_h$ has the single eigenvalue $h+h''$, where primes denote angular derivatives. For an axisymmetric $h=h(\theta)\in C^2(\Sn^{n-1})$ with $n\geq3$, the eigenvalues away from the poles are
\begin{equation}\label{eq:5.21}
 R_{\mathrm{mer}}=h+h'',\qquad R_{\mathrm{az}}=h+\cot\theta\,h'.
\end{equation}
The meridional and azimuthal subspaces have dimensions $1$ and $n-2$, respectively. Indeed, for the round metric $d\theta^2+\sin^2\theta\,g_{\Sn^{n-2}}$ and a unit azimuthal tangent $E$,
\[
 \nabla_{\partial_\theta}\partial_\theta=0,\qquad
 \nabla_E\partial_\theta=\frac{\partial_\theta(\sin^2\theta)}{2\sin^2\theta}E
 =\cot\theta\,E.
\]
Differentiating $\nabla_Sh=h'\partial_\theta$ in the two subspaces gives \eqref{eq:5.21}.

Suppose that $h$ is constant near each pole and that $h+h''>0$. At $N=\sin\theta\,\omega_N+\cos\theta\,d$ the component of $X_h(N)$ along $\omega_N$ is
\[
 X_\rho(\theta)=h(\theta)\sin\theta+h'(\theta)\cos\theta.
\]
Then
\begin{equation}\label{eq:5.22}
 X_\rho(0)=X_\rho(\pi)=0,\qquad X_\rho'(\theta)=(h+h'')\cos\theta.
\end{equation}
Consequently,
\[
 X_\rho'(\theta)>0\quad (0<\theta<\pi/2),\qquad X_\rho'(\theta)<0\quad (\pi/2<\theta<\pi).
\]
It follows that
\[
 X_\rho(\theta)>0\qquad(0<\theta<\pi).
\]
Using \eqref{eq:5.21},
\begin{equation}\label{eq:5.23}
 R_{\mathrm{az}}=\frac{X_\rho(\theta)}{\sin\theta}>0.
\end{equation}
At each pole we use $Q_h=hI$ directly. Thus, for axisymmetric functions constant near the poles, it suffices to check $h+h''>0$ and positivity of the polar values.

To construct the outer support function, set
\[
 R_{\mathrm{in}}=r_0+1.2\ell,\qquad \sigma_\ell=\frac\ell{20}.
\]
The open ball of radius $R_{\mathrm{in}}$ contains $\overline B_{R_*}$ since $r_0>R_*$. By \eqref{eq:5.5}, it also contains the lift of $\{a+\ell\xi:P(\xi)\leq1/2\}$, whose points have norm at most $r_0+1.02\ell$.

Write $v_+=\max\{v,0\}$. Let $\mu_\ell$ be the convolution of $v_+$ with a smooth even probability density supported in $(-\sigma_\ell,\sigma_\ell)$. Then $\mu_\ell$ is smooth and convex, with
\begin{equation}\label{eq:5.25}
 \mu_\ell(v)=v_+\quad\text{for }|v|\geq\sigma_\ell,\qquad \mu_\ell(v)\geq v_+,\qquad 0\leq\mu_\ell'(v)\leq1,\qquad \mu_\ell''(v)\geq0.
\end{equation}
The density has mean zero, so convolution preserves the affine pieces outside the transition interval and dominates $v_+$ by convexity. The first derivative is the cumulative distribution function of the density. Define
\begin{equation}\label{eq:5.26}
 h_+[P](N)=R_{\mathrm{in}}+\mu_\ell\bigl(h_{L_1(P)}(N)-R_{\mathrm{in}}\bigr).
\end{equation}
For $n\geq3$, since $a\in\interior\mathcal H=(0,\infty)\times\R$, writing $e=(e_1,e_2)$ gives $e_1>0$. In addition to the smallness requirements on $\ell$ from Section~\ref{sec:4.1}, we impose $\sqrt{0.56\ell/r_0}<e_1/2$ when $n\geq3$, and now fix $\ell$ together with $P_*$, $\mathcal X$, and $\mu_\ell$. Let $\theta_0$ be the angle with $\nu(\theta_0)=e$. By continuity, we fix an open angular interval $A$ centered at $\theta_0$, independent of $P$ and $c$, whose closure stays away from the poles $\{0,\pi\}$ when $n\geq3$, such that
\begin{equation}\label{eq:5.26b}
 a\cdot\nu(\theta)>r_0-0.1\ell\qquad(\theta\in A).
\end{equation}

\begin{lemma}\label{lem:outer-support}
For every $P\in\mathcal X$:
\begin{enumerate}[label=\textup{(\roman*)}]
\item $h_+[P]\in C^2(\Sn^{n-1})$ (smooth if $P$ is smooth) is the support function of a strictly convex body, satisfies
\begin{equation}\label{eq:5.27}
 h_+[P]\geq R_{\mathrm{in}},\qquad h_+[P]\geq h_{L_1(P)},
\end{equation}
and for $n\geq3$ is constant on fixed neighborhoods of the poles with $h_+[P](\pm d)=R_{\mathrm{in}}$;
\item for all $c\in[0.99,1]$ and $\theta\in A$, with $N\in\Sn^{n-1}$ satisfying $\Pi N=\nu(\theta)$,
\begin{equation}\label{eq:5.30}
 H_P(c,\theta)\geq a\cdot\nu(\theta)+1.4\ell >r_0+1.3\ell >R_{\mathrm{in}}+\sigma_\ell,
\end{equation}
and consequently
\begin{equation}\label{eq:5.31}
 h_+[P](N)=H_P(1,\theta)\qquad(\theta\in A).
\end{equation}
\end{enumerate}
\end{lemma}
\begin{proof}
\textup{(i)} Bounds \eqref{eq:5.27} follow directly from \eqref{eq:5.25} and \eqref{eq:5.26}. The function $h_+[P]$ equals $R_{\mathrm{in}}$ unless $h_{L_1(P)}(N)\geq R_{\mathrm{in}}-\sigma_\ell$, where \eqref{eq:5.5} gives
\[
 a\cdot\nu(\theta)\geq R_{\mathrm{in}}-\sigma_\ell-1.43\ell=r_0-0.28\ell,
\]
and hence
\begin{equation}\label{eq:5.28}
 |\nu(\theta)-e|^2=2\left(1-\frac{a\cdot\nu(\theta)}{r_0}\right)\leq\frac{0.56\ell}{r_0}.
\end{equation}
For $n\geq3$, the choice $\sqrt{0.56\ell/r_0}<e_1/2$ and \eqref{eq:5.28} force $\sin\theta>e_1/2$ wherever $h_{L_1(P)}(N)\geq R_{\mathrm{in}}-\sigma_\ell$, so $h_+[P]$ is constant on fixed neighborhoods of the poles with $h_+[P](\pm d)=R_{\mathrm{in}}$ for all $P\in\mathcal X$. Away from the poles (and everywhere for $n=2$), Proposition~\ref{prop:level-support}\textup{(ii)} gives $C^2$ regularity of $h_+[P]$ (and smoothness if $P$ is smooth).

Where $h_{L_1(P)}\geq R_{\mathrm{in}}-\sigma_\ell$, write $H(\theta)=H_P(1,\theta)$ and $v(\theta)=H(\theta)-R_{\mathrm{in}}$. Differentiating \eqref{eq:5.26} twice and using $H=R_{\mathrm{in}}+v$ gives
\begin{equation}\label{eq:5.29}
 \begin{aligned}
 h_+[P]+\partial_{\theta\theta}h_+[P]
 &=(1-\mu_\ell'(v))R_{\mathrm{in}}+\mu_\ell'(v)(H+H'')\\
 &\quad+\mu_\ell(v)-v\mu_\ell'(v)+\mu_\ell''(v)(H')^2.
 \end{aligned}
\end{equation}
Since $v\mu_\ell'(v)\leq v_+$ for either sign of $v$, \eqref{eq:5.25} gives $\mu_\ell(v)-v\mu_\ell'(v)\geq0$ and $\mu_\ell''(v)(H')^2\geq0$. The first two terms in \eqref{eq:5.29} form a convex combination of positive numbers by \eqref{eq:5.18}, so $h_+[P]+\partial_{\theta\theta}h_+[P]>0$. Where $h_{L_1(P)}<R_{\mathrm{in}}-\sigma_\ell$, we have $h_+[P]=R_{\mathrm{in}}$. In dimension two this proves $Q_{h_+[P]}>0$; for $n\geq3$, \eqref{eq:5.22} and \eqref{eq:5.23} give $Q_{h_+[P]}>0$ away from the poles, with $Q_{h_+[P]}=R_{\mathrm{in}}I$ at the poles. By Lemma~\ref{lem:support-criterion}, $h_+[P]$ is the support function of a strictly convex body.

\textup{(ii)} Since $\overline{\mathbb D}_{1.4}\subset\{P<0.99\}$, we may test the support function at $a+1.4\ell\nu(\theta)$ for every direction, giving $H_P(c,\theta)\geq a\cdot\nu(\theta)+1.4\ell$. On $A$ this yields \eqref{eq:5.30}, and \eqref{eq:5.25} then gives \eqref{eq:5.31}.
\end{proof}

\subsection{Variable levels and preservation of curvature}\label{sec:4.4}
On $A$ the level may vary with the normal direction. Let $\lambda$ be a smooth angular function, periodic for $n=2$ and defined on $[0,\pi]$ for $n\geq3$, satisfying
\[
 0.99\leq\lambda\leq1,\qquad \supp(1-\lambda)\Subset A.
\]
Define
\[
 h[P,\lambda](N)=\begin{cases}H_P(\lambda(\theta),\theta),&\theta\in A,\\h_+[P](N),&\theta\notin A.\end{cases}
\]

\begin{lemma}\label{lem:variable-level}
There exists $\delta_{\mathrm{ang}}>0$, independent of $P\in\mathcal X$, such that for every admissible $\lambda$ satisfying
\begin{equation}\label{eq:5.34}
 \norm{\lambda-1}_{C^2}\leq\delta_{\mathrm{ang}},
\end{equation}
the function $h[P,\lambda]$ belongs to $C^2(\Sn^{n-1})$ (and is smooth if $P$ is smooth), is constant near the poles for $n\geq3$, and satisfies
\begin{equation}\label{eq:5.35}
 h[P,\lambda]\geq R_{\mathrm{in}},\qquad Q_{h[P,\lambda]}>0.
\end{equation}
Thus $h[P,\lambda]$ is the support function of a strictly convex body, and on $A$ the section coordinates of its contact point with outer normal $\nu(\theta)$ are
\[
 h\nu+h'T=a+\ell\xi_P(\lambda(\theta),\theta)+\partial_c H_P(\lambda(\theta),\theta)\lambda'(\theta)T.
\]
Moreover, $h[P,\lambda]\leq h_+[P]\leq r_0+1.43\ell$, and for all $P,\tilde P\in\mathcal X$,
\[
 \norm{h[P,\lambda]-h[\tilde P,\lambda]}_\infty\leq\frac\ell{1.39}\norm{P-\tilde P}_\infty.
\]
\end{lemma}
\begin{proof}
Since $\lambda=1$ near the endpoints of $A$, \eqref{eq:5.31} gives agreement with $h_+[P]$ on the inner side of each endpoint, so $h[P,\lambda]$ is $C^2$ on $\Sn^{n-1}$ (and smooth if $P$ is smooth), and for $n\geq3$ it coincides with $h_+[P]$ near the poles. On $A$, writing $h=h[P,\lambda]$ and evaluating $H_P$ and its partial derivatives at $(\lambda(\theta),\theta)$, the chain rule gives
\[
 \begin{aligned}
 h'&=\partial_\theta H_P+\partial_cH_P\lambda',\\
 h+h''&=H_P+\partial_{\theta\theta}H_P+2\partial_{\theta c}H_P\lambda'
             +\partial_{cc}H_P(\lambda')^2+\partial_cH_P\lambda''.
 \end{aligned}
\]
Combining \eqref{eq:5.18} and \eqref{eq:5.19} yields
\[
 h+h''\geq\frac{1.39}{1.01}\ell-C\ell\bigl(\norm{\lambda'}_\infty+\norm{\lambda'}_\infty^2+\norm{\lambda''}_\infty\bigr).
\]
Choose $\delta_{\mathrm{ang}}>0$ independently of $P\in\mathcal X$ so that
\[
 C(2\delta_{\mathrm{ang}}+\delta_{\mathrm{ang}}^2)<\frac{1.39}{1.01}.
\]
Under \eqref{eq:5.34}, this implies $h+h''>0$ on $A$; outside $A$ we have $h[P,\lambda]=h_+[P]$, so $h[P,\lambda]+\partial_{\theta\theta}h[P,\lambda]>0$ globally. The lower bound \eqref{eq:5.30} inside $A$ and \eqref{eq:5.27} outside $A$ give $h[P,\lambda]\geq R_{\mathrm{in}}$. For $n\geq3$, \eqref{eq:5.22}--\eqref{eq:5.23} apply as before, establishing \eqref{eq:5.35}. By Lemma~\ref{lem:support-criterion}, $h[P,\lambda]$ is the support function of a strictly convex body. For $n\geq3$, \eqref{eq:5.23} gives $X_\rho>0$ on $A$, so projection preserves the radial component of the contact point; the section formula on $A$ then follows from \eqref{eq:5.13} and \eqref{eq:5.16}.

Finally, \eqref{eq:5.16} and \eqref{eq:5.31} give $h[P,\lambda]\leq h_+[P]$. In the transition interval $\mu_\ell(v)\leq\mu_\ell(\sigma_\ell)=\sigma_\ell$, and elsewhere \eqref{eq:5.25} gives the exact maximum in \eqref{eq:5.26}, so
\[
 h_+[P]\leq\max\{R_{\mathrm{in}}+\sigma_\ell,r_0+1.43\ell\}=r_0+1.43\ell.
\]
Using \eqref{eq:5.20} at $c=\lambda(\theta)$ on $A$ and at $c=1$ outside $A$, together with $0\leq\mu_\ell'\leq1$, yields the uniform Lipschitz bound in $P$.
\end{proof}

\subsection{A profile flat on a Cantor set}\label{sec:4.5}
Taking the maximum of a fixed angular profile and a $t$-dependent level creates a corner (a jump in the angular derivative) wherever the two branches cross transversely. To obtain smooth maxima at uncountably many levels, we construct a strictly increasing function on $[0,1]$ whose positive-order derivatives vanish on the middle-thirds Cantor set $\Cset$ of Section~\ref{sec:1}.

Write the complementary intervals as
\[
 (0,1)\setminus\Cset=\bigcup_{j=1}^\infty(a_j,b_j),\qquad d_j=b_j-a_j.
\]
The intervals are pairwise disjoint and satisfy
\[
 \sum_{j=1}^\infty d_j\leq1.
\]
Using the function $\psi$ from \eqref{eq:4.8}, define
\[
 \varphi(v)=\psi(v)\psi(1-v).
\]
Then
\[
 \varphi\in C_c^\infty(\R),\qquad \varphi>0\quad\text{on }(0,1),\qquad \supp\varphi=[0,1].
\]
All derivatives of $\varphi$, including $\varphi$ itself, vanish at both endpoints. Define
\begin{equation}\label{eq:5.37}
 w(s)=\sum_{j=1}^\infty e^{-1/d_j}\varphi\left(\frac{s-a_j}{d_j}\right).
\end{equation}
For every integer $m\geq0$,
\[
 \norm{\frac{d^m}{ds^m}\left[e^{-1/d_j}\varphi\left(\frac{s-a_j}{d_j}\right)\right]}_\infty\leq\norm{\varphi^{(m)}}_\infty e^{-1/d_j}d_j^{-m}.
\]
Since
\[
 \sup_{0<r\leq1}e^{-1/r}r^{-m-1}<\infty,
\]
there is a constant $C_m$ such that
\[
 e^{-1/d_j}d_j^{-m}\leq C_md_j.
\]
Therefore,
\[
 \sum_{j=1}^\infty e^{-1/d_j}d_j^{-m}<\infty.
\]
The series in \eqref{eq:5.37} and all its derivative series converge uniformly on $\R$, so $w\in C^\infty(\R)$ and we may differentiate term by term. For $s\in\Cset$ and each $j$, either $s\notin[a_j,b_j]$ or $s$ is an endpoint. Thus every summand vanishes to all orders at $s$. On each gap $(a_j,b_j)$ the $j$th summand is positive. Hence
\[
 w\geq0,\qquad w>0\ \text{on }(0,1)\setminus\Cset,\qquad w^{(m)}=0\ \text{on }\Cset\quad(m\geq0).
\]
Set
\begin{equation}\label{eq:5.39}
 g(s)=\frac{\int_{-\infty}^s w(v)\,dv}{\int_\R w(v)\,dv}.
\end{equation}
The denominator $I_w=\int_\R w(v)\,dv$ is finite and positive since $w$ is supported in $[0,1]$ and positive on each gap. For $m\geq1$ we have $g^{(m)}=w^{(m-1)}/I_w$, so
\begin{equation}\label{eq:5.40}
\begin{gathered}
 g\in C^\infty(\R),\qquad g(s)=0\qquad(s\leq0),\qquad g(s)=1\qquad(s\geq1),\\
 g^{(m)}(s)=0\qquad(s\in\Cset,\ m\geq1).
\end{gathered}
\end{equation}
Since $\Cset$ is closed with empty interior, every nonempty open subinterval of $(0,1)$ contains an open interval disjoint from $\Cset$. Thus, for $0\leq s_1<s_2\leq1$,
\[
 g(s_2)-g(s_1)=\frac{\int_{s_1}^{s_2}w(v)\,dv}{\int_\R w(v)\,dv}>0.
\]
In particular, $g$ is strictly increasing on $[0,1]$.

We now transfer $g$ to the interval $A$ centered at $\theta_0$, where $\nu(\theta_0)=e$. Choose $a_{\mathrm{ang}}>0$ small enough that
\[
 [\theta_0-a_{\mathrm{ang}},\theta_0+a_{\mathrm{ang}}]\Subset A.
\]
In dimension two we use a single angular chart on $A$ and extend the cutoff periodically. For $|\theta-\theta_0|<a_{\mathrm{ang}}$, write
\[
 s_{\mathrm{ang}}(\theta)=\frac{|\theta-\theta_0|}{a_{\mathrm{ang}}}.
\]
Define the scalar angular cutoff by
\begin{equation}\label{eq:5.41}
 \omega_{\mathrm{ang}}(\theta)=\begin{cases}1-g(s_{\mathrm{ang}}(\theta)),&|\theta-\theta_0|<a_{\mathrm{ang}},\\0,&\text{otherwise}.\end{cases}
\end{equation}
At the center, $g^{(m)}(0)=0$ for $m\geq1$, so all one-sided derivatives of positive order agree despite the absolute value in $s_{\mathrm{ang}}$. At the two ends, $g(1)=1$ and $g^{(m)}(1)=0$ for $m\geq1$, so the extension by zero is smooth. Hence
\[
 \omega_{\mathrm{ang}}\in C_c^\infty(A),\qquad 0\leq\omega_{\mathrm{ang}}\leq1,\qquad \omega_{\mathrm{ang}}(\theta_0)=1.
\]
Choose $\kappa>0$ such that
\[
 0<\kappa<0.01,\qquad \kappa\norm{\omega_{\mathrm{ang}}}_{C^2}<\delta_{\mathrm{ang}}.
\]
Define the reference profile $\lambda_b$, the levels $c(t)$ and the truncated profiles $\lambda_t$ by
\begin{equation}\label{eq:5.43}
\begin{gathered}
 \lambda_b(\theta)=1-\kappa\omega_{\mathrm{ang}}(\theta),\qquad c(t)=1-\kappa+\kappa g(t),\qquad0\leq t\leq1,\\
 \lambda_t(\theta)=\max\{\lambda_b(\theta),c(t)\}.
\end{gathered}
\end{equation}
The map $c$ is smooth, and strict increase of $g$ gives
\begin{equation}\label{eq:5.44}
 0.99<c(0)=1-\kappa,\qquad c(s)<c(t)\qquad(0\leq s<t\leq1),\qquad c(1)=1.
\end{equation}
The minimum of $\lambda_b$ occurs only at $\theta_0$, and $\lambda_b=1$ precisely on the complement of $(\theta_0-a_{\mathrm{ang}},\theta_0+a_{\mathrm{ang}})$. Neither endpoint level produces a change of branch:
\[
 \lambda_0=\lambda_b,\qquad \lambda_1=1.
\]
For $0<t<1$, equality $\lambda_b(\theta)=c(t)$ is possible only for $|\theta-\theta_0|<a_{\mathrm{ang}}$, where $\lambda_b(\theta)=1-\kappa+\kappa g(s_{\mathrm{ang}}(\theta))$, so equality is equivalent to $s_{\mathrm{ang}}(\theta)=t$. The two switching angles are
\begin{equation}\label{eq:5.45}
 \theta=\theta_0\pm a_{\mathrm{ang}}t.
\end{equation}
Between these angles $\lambda_t=c(t)$, and outside them $\lambda_t=\lambda_b$. At either angle, for $m\geq1$,
\[
 \lambda_b^{(m)}(\theta_0\pm a_{\mathrm{ang}}t)
 =\kappa(\pm a_{\mathrm{ang}}^{-1})^m g^{(m)}(t).
\]
If $t\in\Cset\cap(0,1)$, all these derivatives vanish by \eqref{eq:5.40}. Thus the two branches agree to every order, and the endpoint profiles are already smooth. For each $t\in\Cset$ we have $0\leq1-\lambda_t\leq1-\lambda_b$; the first and second derivatives of $\lambda_t$ at each angle are either zero or those of $\lambda_b$. Consequently,
\begin{equation}\label{eq:5.46}
 \lambda_t\in C^\infty,\qquad \norm{\lambda_t-1}_{C^2}\leq\norm{\lambda_b-1}_{C^2}<\delta_{\mathrm{ang}},\qquad t\in\Cset.
\end{equation}
Also $0.99<\lambda_t\leq1$ and $\supp(1-\lambda_t)\subseteq\supp(1-\lambda_b)\Subset A$. Thus all hypotheses of Lemma~\ref{lem:variable-level} hold for $t\in\Cset$.

\subsection{Identification of the actual supports}\label{sec:4.6}
For the contraction in Section~\ref{sec:5}, we assign a reference body to every $P\in\mathcal X$, which requires only $C^2$ regularity. Set
\begin{equation}\label{eq:5.47}
 h_b[P]=h[P,\lambda_b],\qquad K_b(P)=K(h_b[P]),\qquad G_b(P)=\interior K_b(P).
\end{equation}
Since $\lambda_b=\lambda_0$, \eqref{eq:5.46} and \eqref{eq:5.35} give $Q_{h_b[P]}>0$ and $h_b[P]\geq R_{\mathrm{in}}$. By Lemma~\ref{lem:support-criterion}, $K_b(P)$ has support function $h_b[P]$, and by the defining half-space inequalities of $K_b(P)$,
\begin{equation}\label{eq:5.48}
 \overline B_{R_{\mathrm{in}}}\subset K_b(P).
\end{equation}
Lemma~\ref{lem:variable-level} gives the uniform bound $h_b[P]\leq r_0+1.43\ell$ and, for $P,\tilde P\in\mathcal X$,
\begin{equation}\label{eq:5.49}
 \norm{h_b[P]-h_b[\tilde P]}_\infty\leq\frac\ell{1.39}\norm{P-\tilde P}_\infty.
\end{equation}
For $0\leq t\leq1$, define
\begin{equation}\label{eq:5.50}
 G_t(P)=G_b(P)\cup U_{c(t)}(P)^\sharp,\qquad K_t(P)=K_b(P)\cup L_{c(t)}(P).
\end{equation}
The set $G_t(P)$ is open since $U_{c(t)}(P)^\sharp$ is the inverse image of an open set under $\Pi$. The set $K_t(P)$ is compact: both terms are closed and lie in $\overline B_{r_0+1.43\ell}$. By convexity and \eqref{eq:5.48}, $\alpha K_b(P)\subset G_b(P)$ for $0\leq\alpha<1$, so $\overline{G_b(P)}=K_b(P)$. Taking closures in \eqref{eq:5.50} and using \eqref{eq:5.9}, we obtain
\[
 \overline{G_t(P)}=K_t(P).
\]
Proposition~\ref{prop:5.1} characterizes the two unions in \eqref{eq:5.50} at the Cantor levels: $K_t(P)$ equals its convex hull and $G_t(P)=\interior K_t(P)$.
\begin{proposition}\label{prop:5.1}
Let $P\in\mathcal X\cap C^\infty(\overline{\mathbb D}_3)$, and let $G_t(P)$ and $K_t(P)$ ($t\in[0,1]$) be defined by \eqref{eq:5.50}. Then the following assertions hold.
\begin{enumerate}[label=\textup{(\roman*)}]
\item At $t=0$, $G_0(P)=G_b(P)$ and $K_0(P)=K_b(P)$.
\item For all $0\leq s<t\leq1$,
\begin{equation}\label{eq:5.51}
 K_s(P)\subsetneq K_t(P),\qquad \interior(K_t(P)\setminus K_s(P))\neq\varnothing,
\end{equation}
and
\[
 \frac{\ell}{1.44}\bigl(c(t)-c(s)\bigr)\leq d_H\bigl(K_s(P),K_t(P)\bigr)\leq\frac{\ell}{1.39}\bigl(c(t)-c(s)\bigr).
\]
Hence $t\mapsto K_t(P)$ is continuous with respect to the Hausdorff metric.
\item For every $t\in[0,1]$, $G_t(P)$ is bounded, nonempty, and connected, and $\R^n\setminus K_t(P)$ is connected.
\item For every $t\in\Cset$,
\[
 K_t(P)=K(h[P,\lambda_t]),\qquad G_t(P)=\interior K_t(P)=\interior K(h[P,\lambda_t]).
\]
In particular, $G_t(P)$ is a strictly convex bounded domain with $C^\infty$ boundary $\partial G_t(P)$ of everywhere positive principal curvatures.
\end{enumerate}
\end{proposition}
\begin{proof}
\textup{(i)} For $N\in\Sn^{n-1}$, choose $\theta$ with $\nu(\theta)=\Pi N$. By Proposition~\ref{prop:level-support}\textup{(i)}, $h_{L_c(P)}(N)=H_P(c,\theta)$. On $A$, $c(0)\leq\lambda_b(\theta)$, so \eqref{eq:5.16} gives
\[
 H_P(c(0),\theta)\leq H_P(\lambda_b(\theta),\theta)=h_b[P](N).
\]
Outside $A$, \eqref{eq:5.27} gives $h_{L_{c(0)}(P)}\leq h_{L_1(P)}\leq h_+[P]=h_b[P]$. Thus every $x\in L_{c(0)}(P)$ satisfies $x\cdot N\leq h_b[P](N)$ for every $N$, so $x\in K_b(P)$ by definition (cf.\ \cite[\S1.7]{S14}). The open set $U_{c(0)}(P)^\sharp$ is therefore contained in $G_b(P)$. Both identities in \textup{(i)} follow from \eqref{eq:5.50}.

\textup{(ii)} For $0\leq s<t\leq1$, \eqref{eq:5.44} and \eqref{eq:5.9} give $E_{c(s)}(P)\subset U_{c(t)}(P)$, whence $K_s(P)\subset K_t(P)$. Choose a unit normal $N_0$ with $\Pi N_0=e=\nu(\theta_0)$. Since $\lambda_b(\theta_0)=c(0)$ and $H_P$ increases with the level, for every $t\in[0,1]$ we have
\[
 h_{K_t(P)}(N_0)=\max\{H_P(c(0),\theta_0),H_P(c(t),\theta_0)\}=H_P(c(t),\theta_0).
\]
In particular,
\begin{equation}\label{eq:5.53}
 h_{K_s(P)}(N_0)<h_{K_t(P)}(N_0)\qquad(s<t).
\end{equation}
Since $K_t(P)=\overline{G_t(P)}$, the open half-space $\{x:x\cdot N_0>h_{K_s(P)}(N_0)\}$ meets $G_t(P)$. The intersection is a nonempty open subset of $K_t(P)\setminus K_s(P)$, proving \eqref{eq:5.51}.

The Hausdorff lower bound follows from a support inequality for arbitrary compact sets (for background see \cite[\S1.8]{S14}). For nonempty compact $K,L$ and a unit vector $N$, take $x\in K$ attaining $h_K(N)$ and $y\in L$ nearest to $x$. Then
\[
 h_K(N)-h_L(N)\leq(x-y)\cdot N\leq |x-y|\leq d_H(K,L).
\]
Interchanging $K,L$ gives $|h_K(N)-h_L(N)|\leq d_H(K,L)$. Applying this bound at $N_0$ and using \eqref{eq:5.16} and \eqref{eq:5.14}, we obtain
\begin{align*}
 d_H(K_s(P),K_t(P))&\geq h_{K_t(P)}(N_0)-h_{K_s(P)}(N_0)\\
 &=\int_{c(s)}^{c(t)}\frac{\ell}{\gamma_P(v,\theta_0)}\,dv
 \geq\frac{\ell}{1.44}\bigl(c(t)-c(s)\bigr).
\end{align*}

For the upper bound, fix $v\in\Sn^1$. Both scaled radii lie in $[1.4,1.43]$, where $\partial_r P(rv)\geq1.39$ by Proposition~\ref{prop:level-support}\textup{(iii)}. The mean value theorem gives
\[
 0<r_P(c(t),v)-r_P(c(s),v)\leq\frac{c(t)-c(s)}{1.39}.
\]
The sublevel sets in $\mathcal H$ are convex and contain $a$. Match each $a+\ell rv\in E_{c(t)}(P)$, $r\geq0$, to $a+\ell\min\{r,r_P(c(s),v)\}v\in E_{c(s)}(P)$. In dimension two no lift is needed. For $n\geq3$, lifting both points at the same azimuth preserves their distance. By nesting,
\[
 d_H(L_{c(s)}(P),L_{c(t)}(P))\leq\frac{\ell}{1.39}(c(t)-c(s)).
\]
Points of the common set $K_b(P)$ match themselves, so $d_H(K_s(P),K_t(P))\leq\frac{\ell}{1.39}(c(t)-c(s))$ as well. Continuity of $c$ now gives Hausdorff continuity.

\textup{(iii)} Fix $t\in[0,1]$ and write $c=c(t)$. By \eqref{eq:5.5}, $a\in U_c(P)$. Since $|a|=r_0<R_{\mathrm{in}}$, \eqref{eq:5.48} gives
\[
 \{a\}^\sharp\subset G_b(P)\cap U_c(P)^\sharp.
\]
The set $G_b(P)$ is convex. In dimension two $U_c(P)^\sharp=U_c(P)$ is convex as well. For $n\geq3$ the sublevel set $E_c(P)$ stays away from the axis, so
\[
 ((\rho,z),\omega)\longmapsto \rho\omega+zd
\]
is a homeomorphism from $U_c(P)\times\Sn^{n-2}$ onto $U_c(P)^\sharp$. Both factors are connected. Thus $G_t(P)$ is a bounded union of two connected open sets with nonempty intersection.

For the exterior we work in the section. Put
\[
 K_b^\flat(P)=\Pi(K_b(P)),\qquad K_t^\flat(P)=\Pi(K_t(P))=K_b^\flat(P)\cup E_c(P).
\]
In dimension two $\Pi$ is the identity. For $n\geq3$, $h_b[P]$ depends only on the polar angle, so the defining inequalities of $K_b(P)$ are invariant under all orthogonal transformations fixing $d$. Thus, for any fixed unit $\omega\in d^\perp$,
\[
 K_b^\flat(P)=\{(\rho,z)\in\mathcal H:\rho\omega+zd\in K_b(P)\}.
\]
In particular, $K_b^\flat(P)$ is convex, being a section of a convex set by a half-plane. In all dimensions we have
\begin{equation}\label{eq:5.54}
 K_b(P)=\Pi^{-1}(K_b^\flat(P)),\qquad K_t(P)=\Pi^{-1}(K_t^\flat(P)).
\end{equation}
Since $a\in\interior\mathcal H$ and $|a|<R_{\mathrm{in}}$, \eqref{eq:5.48} places $a$ in the interior of $K_b^\flat(P)$ in $\mathcal H$. We also have $a\in U_c(P)$. Hence the two convex sets have a common interior point $a$, and their union is star-shaped about $a$.

Take $x\notin K_t(P)$, so $x'=\Pi x\notin K_t^\flat(P)$. Follow the ray
\[
 x'_s=a+s(x'-a),\qquad s\geq1.
\]
If $x'_s\in K_t^\flat(P)$ then the segment from $a$ to $x'_s$ would contain $x'$ and lie in $K_t^\flat(P)$, a contradiction. In dimension two this ray leads to infinity. For $n\geq3$, follow the ray in $\mathcal H$ until it reaches the axis, if it ever does. The polar values $h_b[P](\pm d)=R_{\mathrm{in}}$ from Lemma~\ref{lem:outer-support}\textup{(i)} (as $\pm d$ lie outside the angular patch $A$) and the inner ball in \eqref{eq:5.48} give
\[
 K_t(P)\cap\R d=K_b(P)\cap\R d=\{zd:|z|\leq R_{\mathrm{in}}\},
\]
since $E_c(P)$ misses the axis. Thus any first point $(0,z_*)$ on the axis, including a possible starting point there, satisfies $|z_*|>R_{\mathrm{in}}$. Continue along $(0,z_*+s\sgn(z_*))$, $s\geq0$. If the ray never meets the axis, it stays in $\mathcal H$ to infinity.

For $n\geq3$, lift the path at the azimuth of $x$, chosen arbitrarily for an axial starting point. The inverse image identity \eqref{eq:5.54} for $K_t(P)$ keeps the lift in the exterior. In every dimension each exterior point can therefore be joined to the exterior of a common large closed ball; since the exterior of a closed ball in $\R^n$ is path connected for $n\geq2$, this proves \textup{(iii)}.

\textup{(iv)} Fix $t\in\Cset$, put $c=c(t)$ and set $\widehat K_t=K(h[P,\lambda_t])$. Smoothness of $P$ and \eqref{eq:5.46} give $h[P,\lambda_t]\in C^\infty(\Sn^{n-1})$. By \eqref{eq:5.35},
\[
 h[P,\lambda_t]\geq R_{\mathrm{in}}>0,\qquad Q_{h[P,\lambda_t]}>0.
\]
Lemma~\ref{lem:support-criterion} (cf.\ \cite[\S2.5]{S14}) gives a strictly convex body $\widehat K_t$ with support function $h[P,\lambda_t]$ and smooth boundary. Its principal radii are the eigenvalues of $Q_{h[P,\lambda_t]}$, so all principal curvatures are positive.

For $\theta\in A$, monotonicity in \eqref{eq:5.16} gives
\[
 h[P,\lambda_t](N)=H_P(\max\{\lambda_b(\theta),c\},\theta)
 =\max\{H_P(\lambda_b(\theta),\theta),H_P(c,\theta)\}.
\]
Outside $A$, $h[P,\lambda_t]=h_b[P]=h_+[P]\geq h_{L_1(P)}\geq h_{L_c(P)}$. Consequently,
\begin{equation}\label{eq:5.55}
 h[P,\lambda_t]=\max\{h_b[P],h_{L_c(P)}\}=h_{K_t(P)}.
\end{equation}
Taking a convex hull does not change the maximum of a linear functional. The hull $\conv(K_t(P))$ is compact by \cite[Theorem~1.1.11]{S14}. A compact convex set $K_0$ is determined by its support function. Indeed, for $x\notin K_0$ let $y\in K_0$ minimize the distance to $x$. For every $z\in K_0$, minimizing along $[y,z]$ gives
\[
 (x-y)\cdot(z-y)\leq0,\qquad z\cdot(x-y)\leq y\cdot(x-y)<x\cdot(x-y).
\]
Thus $x$ violates the support inequality in direction $(x-y)/|x-y|$. Applying this characterization to \eqref{eq:5.55} gives $\widehat K_t=\conv(K_t(P))$.

To recover the closed union itself, take $x\in\partial\widehat K_t$ with outer unit normal $N$. Compactness gives $y\in K_t(P)$ with
\[
 y\cdot N=h_{K_t(P)}(N)=h_{\widehat K_t}(N)=x\cdot N.
\]
The supporting hyperplane with normal $N$ meets the strictly convex body $\widehat K_t$ only at $x$. Thus $y=x$ and
\begin{equation}\label{eq:5.56}
 \partial\widehat K_t\subset K_t(P).
\end{equation}
Since $K_t(P)\subseteq\widehat K_t$, \eqref{eq:5.56} gives the disjoint open decomposition
\[
 \R^n\setminus K_t(P)=\bigl(\interior\widehat K_t\setminus K_t(P)\bigr)\,\dot\cup\,\bigl(\R^n\setminus\widehat K_t\bigr).
\]
The left side is connected by \textup{(iii)} and $\R^n\setminus\widehat K_t$ is nonempty, so $\interior\widehat K_t\setminus K_t(P)=\varnothing$, proving $K_t(P)=\widehat K_t$.

It remains to identify the open union. Since $G_t(P)$ is open, $G_t(P)\subseteq\interior K_t(P)$. Take $x\in\interior K_t(P)$. If $n\geq3$ and $x=zd$, then a small axial segment around $x$ lies in $K_t(P)\cap\R d$, so the axial characterization in \textup{(iii)} gives $|z|<R_{\mathrm{in}}$, and hence $x\in G_b(P)$ by \eqref{eq:5.48}. In all other cases, $x'=\Pi x$ is an interior point of $K_t^\flat(P)$ in $\mathcal H$: for $n=2$ the map $\Pi$ is the identity, while off the axis for $n\geq3$ a small ball about $x$ in $K_t(P)$ contains a meridian disk centered at $x$ whose image under $\Pi$ is a disk about $x'$.

Choose $s>1$ close enough to $1$ that $y=a+s(x'-a)\in K_t^\flat(P)$. Choose $K'\in\{K_b^\flat(P),E_c(P)\}$ with $y\in K'$. Since $a\in\interior K'$, there exists $\varrho>0$ with $a+\mathbb D_\varrho\subset K'$. Convexity gives
\[
 x'=(1-s^{-1})a+s^{-1}y,\qquad
 x'+\mathbb D_{(1-s^{-1})\varrho}=(1-s^{-1})(a+\mathbb D_\varrho)+s^{-1}y\subset K'
\]
(cf.\ \cite[Lemma~1.1.9]{S14}). Thus $x'\in\interior K_b^\flat(P)\cup U_c(P)$. The inverse image of $\interior K_b^\flat(P)$ is open and lies in $K_b(P)$ by \textup{(iii)}, hence in $G_b(P)$. We conclude that $x\in G_b(P)\cup U_c(P)^\sharp=G_t(P)$, proving $G_t(P)=\interior K_t(P)=\interior\widehat K_t$.
\end{proof}
\begin{remark}
The support identity \eqref{eq:5.55} gives $\widehat K_t=\conv\bigl(K_b(P)\cup L_{c(t)}(P)\bigr)$. Strict convexity gives the boundary covering \eqref{eq:5.56}, and exterior connectivity then yields $\widehat K_t=K_b(P)\cup L_{c(t)}(P)$. Because every section contains the common interior point $a$, the lift $L_{c(t)}(P)$ is connected even when it fails to be convex.
\end{remark}
\begin{remark}
For $t\in[0,1]\setminus\Cset$ the union $K_t(P)$ is not convex. To see this, put $c=c(t)$ and take either angle $\theta_* = \theta_0\pm a_{\mathrm{ang}}t$ in \eqref{eq:5.45}. Let $N(\theta)=\nu(\theta)$ in dimension two and $N(\theta)=\sin\theta\,\omega+\cos\theta\,d$ at a fixed azimuth $\omega$ in higher dimensions. The support functions of $K_b(P)$ and $L_c(P)$ agree at $N(\theta_*)$. Since $g'(t)>0$, their angular derivatives differ:
\[
 \left.\frac{d}{d\theta}\bigl(h_b[P](N(\theta))-h_{L_c(P)}(N(\theta))\bigr)\right|_{\theta=\theta_*}
 =\partial_cH_P(c,\theta_*)\lambda_b'(\theta_*)\neq0.
\]
Here $\lambda_b'(\theta_*)=\pm\kappa g'(t)/a_{\mathrm{ang}}$ and \eqref{eq:5.16} gives $\partial_cH_P>0$. Thus the maximum of the two support functions is not differentiable at the crossing.

At $N(\theta_*)$, each of $K_b(P)$ and $L_c(P)$ has a unique contact point. For $K_b(P)$ this follows from strict convexity. For $L_c(P)$ the section contact is unique by strict convexity of $E_c(P)$; when $n\geq3$, its $\rho$ coordinate is positive and $\sin\theta_*>0$, so only the azimuth $\omega$ maximizes the scalar product. For either set $K$ with contact point $x_K$, the function $h_K(N(\theta))-x_K\cdot N(\theta)$ has a minimum of zero at $\theta_*$. Therefore
\[
 \left.\frac{d}{d\theta}h_K(N(\theta))\right|_{\theta=\theta_*}=x_K\cdot N'(\theta_*).
\]
The unequal derivatives force two distinct contact points on the supporting hyperplane; since the hyperplane meets $K_t(P)$ only at these two points and misses their midpoint, $K_t(P)$ is nonconvex. For $t\in\Cset\cap(0,1)$, by contrast, all positive-order angular derivatives match at both switching angles by \eqref{eq:5.40} and the chain rule, while at the endpoints $t=0$ and $t=1$ no switching occurs.
\end{remark}

\section{Self-consistent construction and proofs of the main results}\label{sec:5}
Section~\ref{sec:4} associates a convex body $K_b(P)$ to each candidate normalized stream function $P\in\mathcal X$. We now assign to $P$ a smooth contrast supported on $K_b(P)$ and strictly positive throughout its interior; at the fixed point of a contraction mapping, the resulting physical total field has normalized stream function $P$.

\subsection{Smooth coefficients with prescribed positivity sets}\label{sec:5.1}
For any continuous support function $h\in C(\Sn^{n-1})$ of a convex body with nonempty interior, the half-space description of $K(h)$ still applies. Set
\[
 D_h(x)=\min_{N\in\Sn^{n-1}}(h(N)-x\cdot N).
\]
The minimum is attained by compactness. For $r>0$, the inequality $D_h(x)\geq r$ is equivalent to $\overline B_r(x)\subset K(h)$, since the maximum of $y\cdot N$ on $\overline B_r(x)$ is $x\cdot N+r$; hence
\[
 K(h)=\{D_h\geq0\},\qquad \interior K(h)=\{D_h>0\}.
\]
Comparing the expressions under the minimum (and testing $N=x/|x|$ when $x\neq0$, or any unit vector at $x=0$, for the upper bound) yields
\begin{equation}\label{eq:6.2}
\begin{gathered}
 |D_h(x)-D_h(y)|\leq|x-y|,\qquad D_h(x)\leq\norm h_\infty-|x|,\\
 \norm{D_h-D_{\tilde h}}_\infty\leq\norm{h-\tilde h}_\infty.
\end{gathered}
\end{equation}
Choose a nonnegative radial mollifier $\phi\in C_c^\infty(B_1)$ with $\int_{\R^n}\phi(x)\,dx=1$, and set $\phi_r(x)=r^{-n}\phi(x/r)$ and $r_j=2^{-j}$ for $j\geq1$. Shifting the cutoff inward by $2r_j$ before convolution, define
\begin{equation}\label{eq:6.3}
 \mathcal B[h](x)=\sum_{j=1}^\infty 2^{-j^2}\bigl(\phi_{r_j}*(D_h-2r_j)_+\bigr)(x).
\end{equation}

\begin{lemma}\label{lem:bump-functional}
Let $h,\tilde h\in C(\Sn^{n-1})$ be support functions of convex bodies with nonempty interior.
\begin{enumerate}[label=\textup{(\roman*)}]
\item $\mathcal B[h]\in C_c^\infty(\R^n)$ satisfies
\begin{equation}\label{eq:6.4}
 \mathcal B[h]\geq0,\qquad \{\mathcal B[h]>0\}=\interior K(h),
\end{equation}
and $\supp\mathcal B[h]=K(h)$.
\item For every $H>0$ and every integer $m\geq0$, whenever $\norm h_\infty,\norm{\tilde h}_\infty\leq H$,
\begin{equation}\label{eq:6.5}
\begin{gathered}
 \norm{\mathcal B[h]-\mathcal B[\tilde h]}_{C^m}\leq C_m\norm{h-\tilde h}_\infty,\\
 \sup_{\norm h_\infty\leq H}\norm{\mathcal B[h]}_{C^m}\leq C_{m,H}.
\end{gathered}
\end{equation}
\item If $O$ is an orthogonal symmetry of $K(h)$, then $\mathcal B[h](Ox)=\mathcal B[h](x)$ for all $x\in\R^n$.
\end{enumerate}
\end{lemma}
\begin{proof}
\textup{(i)} If the $j$th summand in \eqref{eq:6.3} is positive at $x$, then there exists $y$ with $|x-y|<r_j$ and $D_h(y)>2r_j$, so $D_h(x)\geq D_h(y)-|x-y|>r_j$ by \eqref{eq:6.2}. Conversely, if $D_h(x)>0$, choosing $j$ with $3r_j<D_h(x)$ gives $D_h(y)-2r_j\geq D_h(x)-3r_j>0$ for all $y\in B_{r_j}(x)$; since $\phi_{r_j}\geq0$ has integral one, the $j$th summand is positive. This proves \eqref{eq:6.4}, and $\supp\mathcal B[h]=K(h)$ follows because a convex body is the closure of its interior.

\textup{(ii)} Write $f_{h,j}=(D_h-2r_j)_+$. If $\norm h_\infty\leq H$, all summands are supported in $\overline B_H$ by \eqref{eq:6.2}. Since the positive part is $1$-Lipschitz,
\[
 \norm{f_{h,j}}_\infty\leq H,\qquad
 \norm{f_{h,j}-f_{\tilde h,j}}_\infty\leq\norm{D_h-D_{\tilde h}}_\infty\leq\norm{h-\tilde h}_\infty.
\]
For any multi-index $\alpha$ and $f\in L^\infty(\R^n)$,
\[
 \norm{\partial^\alpha(\phi_{r_j}*f)}_\infty
 \leq\norm{\partial^\alpha\phi_{r_j}}_1\norm f_\infty
 =2^{j|\alpha|}\norm{\partial^\alpha\phi}_1\norm f_\infty.
\]
Since $\sum_{j\geq1}2^{-j^2+j|\alpha|}<\infty$, the derivative series converge uniformly in every order, giving $\mathcal B[h]\in C_c^\infty(\R^n)$ and \eqref{eq:6.5}.

\textup{(iii)} If $O$ is an orthogonal symmetry of $K(h)$, then $h(ON)=h(N)$ and hence $D_h(Ox)=D_h(x)$. Changing variables in each convolution and using radiality of $\phi$ gives $\mathcal B[h](Ox)=\mathcal B[h](x)$.
\end{proof}
\begin{remark}
In \eqref{eq:6.3}, every derivative of $\mathcal B[h]$ is controlled by the uniform norm of $h$ via \eqref{eq:6.5}. This prevents a loss of derivatives in the fixed-point argument.
\end{remark}
\subsection{The normalized stream-function contraction}\label{sec:5.2}
Fix the scale $\ell$ and the profile $\lambda_b$ from Section~\ref{sec:4}. For $P\in\mathcal X$ and $\delta>0$, define
\begin{equation}\label{eq:6.6}
 q[P]=q_*+\delta\mathcal B[h_b[P]],
\end{equation}
where $h_b[P]$ is given by \eqref{eq:5.47}. Since $G(q_*)=B_{R_*}\subset B_{R_{\mathrm{in}}}\subset G_b(P)$ by Theorem~\ref{thm:3.1} and \eqref{eq:5.48}, Lemma~\ref{lem:bump-functional}\textup{(i)} and \eqref{eq:6.6} yield
\[
 G(q[P])=G(q_*)\cup\interior K_b(P)=G_b(P),\qquad
 \supp(q[P]-1)=K_b(P).
\]
By \eqref{eq:5.3} and \eqref{eq:5.49},
\[
 \norm{h_b[P]}_\infty\leq\norm{h_b[P_*]}_\infty+\frac{0.004\ell}{1.39}=:H.
\]
Choose an open ball $B=B_R$ and a closed ball $K$ satisfying
\[
 \overline B_H\cup(\overline D_0)^\sharp\Subset B=B_R\Subset K,
\]
so that $q[P]\in\mathcal A_R$ for every $P\in\mathcal X$. Let $u[P]$ denote the physical total field for $q[P]$. On $D_0$, fix the sign $\vartheta=\sgn D_{u_*}(a)$ and normalization $S_{u[P]}(a)=0$ in \eqref{eq:4.3}, and define
\begin{equation}\label{eq:6.10}
 \mathcal F_\delta(P)(\xi)=\frac{S_{u[P]}(a+\ell\xi)}\tau,\qquad \xi\in\overline{\mathbb D}_3.
\end{equation}
By \eqref{eq:5.1} and Theorem~\ref{thm:3.1}, set
\[
 m_*=\min_{\overline D_0}\vartheta D_{u_*}>0,\qquad A_*=\norm{u_*^{s,\infty}}_\infty>0.
\]

\begin{proposition}\label{prop:fixed-point}
For sufficiently small $0<\delta\leq1$, the map $\mathcal F_\delta:\mathcal X\to\mathcal X$ defined by \eqref{eq:6.10} is a $1/2$-contraction in $\norm{\cdot}_{(2)}$ and admits a unique fixed point $P_b\in\mathcal X$:
\begin{equation}\label{eq:6.13}
 P_b=\mathcal F_\delta(P_b).
\end{equation}
Defining
\begin{equation}\label{eq:6.14}
 q_b=q[P_b],\qquad u_b=u[P_b],\qquad S_b=S_{u_b},
\end{equation}
we have $q_b\in\mathcal A_R$ (invariant under every orthogonal transformation fixing $d$ when $n\geq3$), $G(q_b)=G_b(P_b)$, $\supp(q_b-1)=K_b(P_b)$, $u_b\in C^\infty(\R^n)$, $S_b\in C^\infty(D_0)$, and
\begin{equation}\label{eq:6.15}
 P_b(\xi)=\frac{S_b(a+\ell\xi)}\tau\qquad(\xi\in\overline{\mathbb D}_3),
\end{equation}
together with the positivity and nonvanishing bounds
\begin{equation}\label{eq:6.16}
 \min_{\overline D_0}\vartheta D_{u_b}>0,\qquad \norm{u_b}_{C^1(D_0)}\leq\norm{u_*}_{C^1(D_0)}+1,
\end{equation}
and
\begin{equation}\label{eq:6.17}
 \norm{u_b^{s,\infty}-u_*^{s,\infty}}_\infty<\frac12\norm{u_*^{s,\infty}}_\infty.
\end{equation}
Hence $\norm{u_b^{s,\infty}}_\infty>A_*/2>0$.
\end{proposition}
\begin{proof}
The proof proceeds in three steps: we first derive $C^2$ stability of the physical fields and preserve axial symmetry (Step~1), then establish the contraction estimate \eqref{eq:6.11} for $\mathcal F_\delta$ (Step~2), and finally choose $\delta$, extract the fixed point $P_b$, and verify smoothness together with \eqref{eq:6.15}--\eqref{eq:6.17} (Step~3). Throughout, $C_\ell$ denotes constants that may depend on the fixed data, scale, profile, and balls, but not on $P,\tilde P\in\mathcal X$ or $0<\delta\leq1$.

\medskip\noindent\textbf{Step 1.} We establish $C^2(K)$ field stability in $P$ and verify orthogonal invariance about $d$ for $n\geq3$.

Equations \eqref{eq:5.49} and \eqref{eq:6.5} give
\begin{equation}\label{eq:6.8}
\begin{gathered}
 \norm{q[P]-q_*}_{C^1}\leq C_\ell\delta,\\
 \norm{q[P]-q[\tilde P]}_{C^1}\leq C_\ell\delta\norm{P-\tilde P}_\infty.
\end{gathered}
\end{equation}
Fix a finite $p\geq2$ with $p>n/2$. Since
\[
 \norm{q[P]-q_*}_{L^p(B)}\leq |B|^{1/p}\norm{q[P]-q_*}_\infty\leq C_\ell\delta,
\]
all coefficients $q[P]$ lie in the neighborhood of \eqref{eq:2.6} with $q_{\mathrm{ref}}=q_*$ for sufficiently small $\delta$, and their $C^1$ norms are uniformly bounded by \eqref{eq:6.8}. Applying \eqref{eq:2.15} of Proposition~\ref{prop:stability} first with $q_*$ and then with $q[\tilde P]$ gives
\begin{equation}\label{eq:6.9}
\begin{gathered}
 \norm{u[P]-u_*}_{C^2(K)}\leq C_\ell\delta,\\
 \norm{u[P]-u[\tilde P]}_{C^2(K)}\leq C_\ell\delta\norm{P-\tilde P}_\infty.
\end{gathered}
\end{equation}
For $n\geq3$, let $O$ be an orthogonal transformation of $\R^n$ satisfying $Od=d$. Since $h_b[P]$ depends only on the polar angle and $q_*$ is radial, Lemma~\ref{lem:bump-functional}\textup{(iii)} gives $q[P](Ox)=q[P](x)$. The incident wave and radiation condition are also invariant under $O$, so uniqueness gives $u[P](Ox)=u[P](x)$. Restricting to $(\rho,z)\mapsto\rho\omega+zd$ for a fixed unit vector $\omega\perp d$ bounds the section $C^2$ norms on $D_0$ by the ambient norms on $K$ up to a fixed factor; in dimension two the section map is the identity.

\medskip\noindent\textbf{Step 2.} We transfer the $C^2(K)$ field estimates to the $\norm{\cdot}_{(2)}$ bounds \eqref{eq:6.11} for $\mathcal F_\delta$.

For any two fields $u,v$ among $u_*$ and the $u[P]$, we have
\[
 J_u-J_v=\operatorname{Im}\bigl((\overline u-\overline v)\nabla u+\overline v\nabla(u-v)\bigr).
\]
The uniform $C^2(K)$ bound from \eqref{eq:6.9}, the product rule, and \eqref{eq:4.3} yield
\[
 \norm{\nabla(S_u-S_v)}_{C^1(D_0)}
 \leq C\norm{J_u-J_v}_{C^1(D_0)}
 \leq C'\norm{u-v}_{C^2(K)},
\]
since $W$ is bounded with bounded first derivatives on $D_0$. Writing $Z=S_u-S_v$, the normalization $Z(a)=0$ gives
\[
 Z(x')=\int_0^1\nabla Z\bigl(a+s(x'-a)\bigr)\cdot(x'-a)\,ds,
 \qquad x'\in D_0,
\]
so $\norm Z_{C^2(D_0)}\leq C\norm{u-v}_{C^2(K)}$. Under the scaling \eqref{eq:5.2},
\[
 \partial_\xi^\alpha(P[u]-P[v])(\xi)
 =\frac{\ell^{|\alpha|}}{\tau}(\partial^\alpha Z)(a+\ell\xi),\qquad |\alpha|\leq2,
\]
whence \eqref{eq:6.9} gives
\begin{equation}\label{eq:6.11}
\begin{gathered}
 \norm{\mathcal F_\delta(P)-P_*}_{(2)}\leq C_\ell\delta,\\
 \norm{\mathcal F_\delta(P)-\mathcal F_\delta(\tilde P)}_{(2)}\leq C_\ell\delta\norm{P-\tilde P}_\infty \leq C_\ell\delta\norm{P-\tilde P}_{(2)}.
\end{gathered}
\end{equation}

\medskip\noindent\textbf{Step 3.} We fix $\delta$, extract the fixed point $P_b$, and establish smoothness along with \eqref{eq:6.15}--\eqref{eq:6.17}.

Writing $u[P]^{s,\infty}$ for the far field of the scattered wave for $q[P]$, bilinearity of \eqref{eq:3.2} together with \eqref{eq:6.9} and \eqref{eq:2.11} yields
\begin{subequations}\label{eq:6.12}
\begin{align}
 \norm{D_{u[P]}-D_{u_*}}_{C(\overline D_0)}+\norm{u[P]-u_*}_{C^1(D_0)}
 &\leq C\norm{u[P]-u_*}_{C^2(K)}\leq C_\ell\delta,\label{eq:6.12a}\\
 \norm{u[P]^{s,\infty}-u_*^{s,\infty}}_\infty
 &\leq C\norm{q[P]-q_*}_{L^p(B)}\leq C_\ell\delta.\label{eq:6.12b}
\end{align}
\end{subequations}
Take $C_\ell$ large enough for \eqref{eq:6.11} and \eqref{eq:6.12}, and fix $0<\delta\leq1$ so small that all $q[P]$ ($P\in\mathcal X$) lie in the $L^p(B)$ ball $\mathcal U$ centered at $q_*$ from \eqref{eq:2.6} and
\[
 C_\ell\delta<\min\{0.004,1/2\},\qquad C_\ell\delta<\min\{m_*/2,1,A_*/2\}.
\]
Equations \eqref{eq:5.3} and \eqref{eq:6.11} then give
\[
 \mathcal F_\delta(\mathcal X)\subset\mathcal X,\qquad
 \norm{\mathcal F_\delta(P)-\mathcal F_\delta(\tilde P)}_{(2)}\leq\frac12\norm{P-\tilde P}_{(2)}.
\]
For $P\in C^2(\overline{\mathbb D}_3;\R)$, Euclidean vector and matrix norm bounds in dimension two give
\[
 \max_{|\alpha|\leq2}\norm{\partial^\alpha P}_\infty
 \leq\norm P_{(2)}\leq2\max_{|\alpha|\leq2}\norm{\partial^\alpha P}_\infty,
\]
so $\mathcal X$ is a nonempty closed ball in the Banach space $C^2(\overline{\mathbb D}_3;\R)$ with an equivalent norm. By Banach's contraction principle \cite[\S2, Th\'eor\`eme~6]{Banach22}, $\mathcal F_\delta$ has a unique fixed point $P_b\in\mathcal X$ satisfying \eqref{eq:6.13}. Defining $q_b,u_b,S_b$ by \eqref{eq:6.14}, identity \eqref{eq:6.15} follows from \eqref{eq:6.10}. By \eqref{eq:6.5}--\eqref{eq:6.6} and the choice of $B$, $q_b-1\in C_c^\infty(B)$; iterating \eqref{eq:2.13} in \eqref{eq:2.4} on arbitrarily large closed balls gives $u_b\in C^\infty(\R^n)$, and \eqref{eq:4.3} gives smoothness of $S_b$ on a neighborhood of $a+\ell\overline{\mathbb D}_3\subset D_0$. Finally, evaluating \eqref{eq:6.12} at $P_b$ gives \eqref{eq:6.16}--\eqref{eq:6.17}.
\end{proof}
\begin{remark}
With the initial radial pair $(q_*,u_*)$, scale $\ell$, and angular profile fixed, each sufficiently small $\delta$ yields a reference medium $q_b$ independent of $\varepsilon$; while the admissible range of $\varepsilon$ may depend on $q_b$, the support geometry remains independent of $\varepsilon$.
\end{remark}
\subsection{Proofs of the main theorem and its consequences}\label{sec:5.3}
Equation \eqref{eq:6.15} identifies the sublevel sets of $P_b$ with those of the stream function $S_b$.
\begin{proof}[Proof of Theorem~\ref{thm:1.1}]
Take $P_b,q_b,u_b,S_b$ from Proposition~\ref{prop:fixed-point}. Set $D=a+\ell\mathbb D_3\Subset D_0$ and take sublevel sets of $S_b$ within $D$. Recall that $0<\tau=\alpha_*\ell^2\leq1/4$. By \eqref{eq:5.5} and \eqref{eq:6.15},
\[
 \{S_b\leq\tau\}=\{a+\ell\xi:\xi\in\overline{\mathbb D}_3,\ P_b(\xi)\leq1\}
 \subset a+\ell\mathbb D_{1.43}\Subset D.
\]
The lift of a compact section set is compact since $\Pi$ is continuous and $|\Pi x|=|x|$. As $R_{\mathrm{in}}=r_0+1.2\ell$, the same estimates give
\[
 \{a\}^\sharp\subset\{S_b\leq\tau/2\}^\sharp
 \subset\overline B_{r_0+1.02\ell}\Subset B_{R_{\mathrm{in}}}
 \subset G_b(P_b)=G(q_b).
\]
The first inclusion follows from the normalization $S_b(a)=0$. This proves \eqref{eq:4.9}. On $\{\tau/2\leq S_b\leq\tau\}$, the field bound in \eqref{eq:6.16} allows us to apply \eqref{eq:5.6} and \eqref{eq:5.7}. By the choice of $\ell$,
\[
 \frac{|\nabla S_b|^2}{2\tau^2}
 =\frac{|\nabla_\xi P_b|^2}{2\ell^2}>\frac{0.46}{\ell^2}>|\mathcal LS_b+2C_{u_b}|.
\]
Thus \eqref{eq:4.10} holds as well.

Let $\eta_0>0$ be the constant given by Proposition~\ref{prop:4.2} for $q_b$. By \eqref{eq:5.43} and \eqref{eq:5.44}, $0.99<c(0)\leq c(t)\leq c(1)=1$. For $0\leq t\leq1$ and $0<\varepsilon\leq\varepsilon_*:=\eta_0$, set
\begin{equation}\label{eq:6.18}
 q_{t,\varepsilon}=\widehat q_{c(t),\varepsilon t},\qquad u_{t,\varepsilon}=\widehat u_{c(t),\varepsilon t}.
\end{equation}
At $t=0$ the multiplier in \eqref{eq:4.11} is identically one, so
\[
 q_{0,\varepsilon}=q_b,\qquad u_{0,\varepsilon}=u_b.
\]
For $t>0$ the amplitude satisfies $0<\varepsilon t\leq\eta_0$. Proposition~\ref{prop:4.2} gives a smooth real coefficient $q_{t,\varepsilon}\geq1$ that agrees with $q_b$ outside $D^\sharp$. Since $\overline{D^\sharp}\subset B_R$ for the ball $B_R$ chosen in Section~\ref{sec:5.2}, $q_b,q_{t,\varepsilon}\in\mathcal A_R$ for all $t\in[0,1]$. For $n\geq3$, the modification depends only on $(\rho,z)$ and is supported away from the axis. It preserves invariance under every orthogonal transformation fixing $d$.

For $t>0$, equations \eqref{eq:6.15} and \eqref{eq:5.9} identify the open sublevel set:
\[
 \{S_b<c(t)\tau\}=\{a+\ell\xi:\xi\in\mathbb D_3,\ P_b(\xi)<c(t)\}=U_{c(t)}(P_b).
\]
Using \eqref{eq:4.12} and \eqref{eq:5.50}, we obtain
\[
 G(q_{t,\varepsilon})=G_b(P_b)\cup U_{c(t)}(P_b)^\sharp=G_t(P_b).
\]
At $t=0$ we use Proposition~\ref{prop:5.1}\textup{(i)} instead: $G(q_{0,\varepsilon})=G_b(P_b)=G_0(P_b)$. Taking closures and using \eqref{eq:5.9} gives, for every $t\in[0,1]$,
\begin{equation}\label{eq:6.20}
 G(q_{t,\varepsilon})=G_t(P_b),\qquad \Omega(q_{t,\varepsilon})=K_t(P_b).
\end{equation}
Write $G_t=G_t(P_b)$ and $\Omega_t=K_t(P_b)$. Neither set depends on $\varepsilon$. Since $P_b\in\mathcal X\cap C^\infty(\overline{\mathbb D}_3)$, Proposition~\ref{prop:5.1}\textup{(ii)} gives
\[
 \Omega_s\subsetneq\Omega_t,\qquad
 \interior(\Omega_t\setminus\Omega_s)\neq\varnothing
 \qquad(0\leq s<t\leq1).
\]
For $t\in\Cset$, part~\textup{(iv)} of the same proposition shows that $G_t=\interior\Omega_t$ is a nonempty strictly convex domain with smooth boundary and everywhere positive principal curvatures.

By Proposition~\ref{prop:4.2}, $u_{t,\varepsilon}$ is the physical total field and coincides with $u_b$ outside $D^\sharp$; since both correspond to the same incident wave, their scattered fields agree outside $D^\sharp$. Their far-field expansions and \eqref{eq:6.17} yield
\[
 u_{t,\varepsilon}^{s,\infty}=u_b^{s,\infty}\not\equiv0.
\]
Finally, \eqref{eq:4.13} with $\eta=\varepsilon t$ gives
\[
 \norm{q_{t,\varepsilon}-q_b}_{C^m(\R^n)}+\norm{u_{t,\varepsilon}-u_b}_{C^m(\R^n)}\leq C_m\varepsilon t
\]
for each integer $m\geq0$, with $C_m$ independent of $t$ and $\varepsilon$. At $t=0$ both differences vanish. Restricting the family to $t\in\Cset$ proves the theorem.
\end{proof}

\begin{proof}[Proof of Proposition~\ref{prop:parameter-dependence}]
The family \eqref{eq:6.18} satisfies \eqref{eq:1.5}--\eqref{eq:1.8} on $[0,1]$. Equation \eqref{eq:6.20} shows that $G_t$ and $\Omega_t$ are independent of $\varepsilon$. By Proposition~\ref{prop:5.1}\textup{(iii)}, $G_t$ is bounded, nonempty and connected, and $\R^n\setminus\Omega_t$ is connected. Part~\textup{(ii)} gives
\[
 \frac{\ell}{1.44}\bigl(c(t)-c(s)\bigr)\leq d_H(\Omega_s,\Omega_t)
 \leq\frac{\ell}{1.39}\bigl(c(t)-c(s)\bigr)\qquad(0\leq s<t\leq1).
\]
Here $c(t)=1-\kappa+\kappa g(t)$ is smooth by \eqref{eq:5.39}--\eqref{eq:5.40} and strictly increasing by \eqref{eq:5.44}. In particular, the supports vary continuously in the Hausdorff metric.

For fixed $\varepsilon$, the curve $t\mapsto(c(t),\varepsilon t)$ lies in $[0.99,1]\times[0,\eta_0]$ on $[0,1]$ and extends smoothly past both endpoints by \eqref{eq:5.39}. Compose this curve with
\[
 (c,\eta)\longmapsto
 \bigl(\widehat q_{c,\eta}-q_b,\widehat u_{c,\eta}-u_b\bigr).
\]
By Proposition~\ref{prop:4.2} this map extends smoothly to a neighborhood of $[0.99,1]\times[0,\eta_0]$ in every $C^m(\R^n)$ norm. The composition is therefore smooth at both endpoints, including the case $\varepsilon=\eta_0$.
\end{proof}

\begin{proof}[Proof of Corollary~\ref{cor:absence-order}]
Fix $2\leq p<\infty$ with $p>n/2$ and apply \eqref{eq:2.6} on $B=B_R$ with $q_{\mathrm{ref}}=q_b$. Since $V_B$ is bounded on $L^2(B)$ and
\[
 M_q\leq\norm{(I-T_q)^{-1}}_{2\to2}\norm{V_B}_{2\to2},\qquad
 \norm{q-q_b}_{L^p(B)}\leq |B|^{1/p}\norm{q-q_b}_\infty,
\]
there exist $r_b>0$ and $M_b^*>0$ such that
\[
 \norm{q-q_b}_\infty<r_b\quad\Longrightarrow\quad M_q\leq M_b^*
\]
for all $q\in\mathcal A_R$. The estimate \eqref{eq:1.8} with $m=0$ gives
$\norm{q_{t,\varepsilon}-q_b}_\infty\leq C_0\varepsilon$
uniformly for $t\in[0,1]$. Decrease $\varepsilon_*>0$ if necessary so that
\[
 \varepsilon_*\leq\eta_0,\qquad C_0\varepsilon_*<r_b,\qquad 2M_b^*C_0\varepsilon_*<1.
\]
Let $q$ and $\tilde q$ be distinct coefficients in the extended family, possibly with different amplitudes. Then
\begin{align*}
 M_q\norm{\tilde q-q}_\infty
 &\leq M_b^*\bigl(\norm{\tilde q-q_b}_\infty+\norm{q-q_b}_\infty\bigr)\\
 &\leq2M_b^*C_0\varepsilon_*<1.
\end{align*}
Thus \eqref{eq:2.17} holds. The two coefficients have the same far-field pattern by \eqref{eq:1.7} and Proposition~\ref{prop:parameter-dependence}. Either pointwise order would force $q=\tilde q$ by Theorem~\ref{thm:2.1}. Hence the difference takes both signs:
\[
 \inf_{\R^n}(\tilde q-q)<0<\sup_{\R^n}(\tilde q-q).\qedhere
\]
\end{proof}
\begin{remark}
Since the fixed-point equation \eqref{eq:6.13} is independent of $t$, a single reference coefficient $q_b$, together with its total field $u_b$ and normalized stream function $P_b$, generates the entire family. For each fixed $0<\varepsilon\leq\varepsilon_*$, the strict inclusions \eqref{eq:1.6} yield uncountably many distinct strictly convex supports as $t$ ranges over $\Cset$.
\end{remark}
\begin{remark}
For fixed $0\leq s<t\leq1$, the set difference $\Omega_t\setminus\Omega_s$ contains a nonempty open set independent of $\varepsilon$, whereas for every integer $m\geq0$, \eqref{eq:1.8} gives
\[
 \norm{q_{t,\varepsilon}-q_{s,\varepsilon}}_{C^m(\R^n)}
 \leq C_m\varepsilon(t+s)\longrightarrow0\qquad(\varepsilon\downarrow0).
\]
Thus nonnegative contrasts can converge to one another in every finite-order smooth norm while their supports remain distinct and fixed.
\end{remark}
\begin{remark}
Theorem~\ref{thm:1.1} establishes nonuniqueness for strictly convex supports, whereas Theorem~\ref{thm:2.1} forces uniqueness for pointwise ordered coefficients under the smallness condition \eqref{eq:2.17}. Consequently, after reducing $\varepsilon_*$ if necessary, Corollary~\ref{cor:absence-order} rules out pointwise order between any two distinct coefficients in the full interval family. In addition, every derivative of $q_{t,\varepsilon}-1$ vanishes outside $\Omega_t$ and hence, by continuity, on $\partial\Omega_t$; for these contrasts, which vanish to infinite order on $\partial\Omega_t$, the supports grow strictly with $t$ while the far-field pattern remains fixed and nonzero.
\end{remark}

\end{document}